\documentclass[english,a4paper,cleveref,notab,nolineno]{socg-lipics-v2021}
\usepackage{tcolorbox}
\tcbuselibrary{breakable}
\usepackage{amsmath}
\usepackage{mathtools}
\usepackage{amssymb}
\usepackage{amscd}
\usepackage{amsthm}
\usepackage{eucal}
\usepackage{tikz-cd}
\usetikzlibrary{fit,arrows.meta,shapes.geometric,positioning,calc}
\usepackage{blkarray}
\usepackage{graphicx} 
\usepackage{mathdots}
\usepackage{float}
\usepackage{makecell}

\usepackage[ruled,vlined,noend]{algorithm2e}
\SetKwComment{Comment}{$\triangleright$\ }{}
\SetCommentSty{textnormal}
\SetKwInput{Input}{Require}
\SetKwInput{Output}{Ensure}
\SetKw{Continue}{continue}
\DontPrintSemicolon

\usepackage{booktabs}
\usepackage{bbold}

\DeclareMathSymbol{\minus}{\mathbin}{AMSa}{"39}

\usepackage{colortbl}

\definecolor{lightblue}{rgb}{0.4,0.5,1}
\definecolor{lightred}{rgb}{1,0.5,0.5}
\definecolor{lightpurple}{rgb}{0.8,0.5,1}

\newcommand{\lbcell}{\cellcolor{lightblue}}
\newcommand{\lrcell}{\cellcolor{lightred}}
\newcommand{\lpcell}{\cellcolor{lightpurple}}

\newtcolorbox{importantbox}{
    colback=orange!5,
    colframe=orange!70!black,
    fonttitle=\bfseries,
    title=Key Insight,
    breakable
}

\newtcolorbox{notebox}{
    colback=blue!5,
    colframe=blue!50!black,
    fonttitle=\bfseries,
    title=Note,
    breakable
}

\hideLIPIcs 

\newcommand{\cancel}[1]{}
\usepackage{soul,hyperref}
\usepackage[normalem]{ulem}

\usepackage[all]{xy}

\usepackage{extarrows}
\usepackage{kbordermatrix}
\usepackage{todonotes}

\newcommand{\BRow}{\operatorname{Row}}
\newcommand{\BCol}{\operatorname{Col}}
\newcommand{\Mat}{\operatorname{Mat}}
\newcommand{\basis}{\operatorname{basis}}
\newcommand{\gr}{\operatorname{gr}}

\newcommand{\diag}{\operatorname{diag}}
\newcommand{\N}{\mathbb{N}}
\newcommand{\im}{\text{im}\hspace{1pt}}
\newcommand{\Ker}{\text{ker}\hspace{1pt}}

\newcommand{\field}{\Bbbk}

\DeclareMathOperator{\cok}{coker}

\newcommand{\Z}{\mathbb{Z}}

\definecolor{gradeG}{RGB}{0,0,0}       
\definecolor{gradeUpset}{RGB}{220,0,0}   
\definecolor{gradeReduce}{RGB}{0,0,220}  

\def\id{\mathsf{id}}

\nolinenumbers

\title{Decomposing Persistence Modules Efficiently in Theory and Practice}

\author{Tamal K. Dey}{Department of Computer Science, Purdue University, West Lafayette, USA}{tamaldey@purdue.edu}{https://orcid.org/0000-0001-5160-9738}{}

\author{Maksim Lavrenko}{Department of Computer Science, Purdue University, West Lafayette, USA}{mlavrenk@purdue.edu}{https://orcid.org/0009-0006-5830-8974}{}

\authorrunning{T. Dey, M. Lavrenko}

\Copyright{Tamal K. Dey and Maksim Lavrenko}

\ccsdesc{Theory of computation~Computational geometry}
\ccsdesc{Mathematics of computing~Algebraic topology}

\keywords{Persistence modules, Decompositions, Presentation, Graded matrix, Matrix Diagonalization}

\funding{This research was partially supported by the National Science Foundation under CCF-2437030 and DMS-2301360.}

\category{}

\supplement{}

\EventEditors{}
\EventLongTitle{43rd International Symposium on Computational Geometry (SoCG 2027)}
\EventShortTitle{SoCG 2027}
\EventAcronym{SoCG}
\EventYear{2027}
\EventDate{June 21--25, 2027}
\EventLocation{Indian Institute of Science, Bengaluru, India}
\SeriesVolume{}
\ArticleNo{XX}

\begin{document}

\maketitle

\begin{abstract}
  We consider the problem of computing a decomposition of a finitely generated persistence module into indecomposables from its presentation.
  Over a fixed finite field, a polynomial-time algorithm for the problem is known, but the existing general-purpose software (Meat-Axe) runs slowly on typical large inputs in topological data analysis (TDA).
  On the other hand, a recent algorithm (AIDA) designed in topological data analysis runs much faster in practice but has exponential complexity in terms of a parameter dictated by the maximum number of relations sharing a grade.
  This exponential dependence slows down its associated software when this parameter reaches a modest value.
  We propose polynomial-time preprocessing techniques that split the input module into smaller direct summands and identify summands that are already indecomposable.
  For each remaining summand, we compute a change of generator basis and refine its grading to make the generator grades distinct while preserving an indecomposable decomposition.
  Applying AIDA to the resulting anti-transposed matrices then recovers the remaining indecomposables in polynomial time.
  Our experiments show that this entire polynomial-time pipeline beats the state of the art severalfold.
\end{abstract}

\section{Introduction}
\label{sec:introduction}
Decomposition of persistence modules into indecomposables is a fundamental algebraic concept utilized in topological data analysis (TDA).
In the one-parameter case, where persistence modules are finitely presented representations of a totally ordered set, say $\Z$, we have a unique decomposition up to isomorphism into the so-called \emph{intervals} constituting the \emph{barcode}.
A plethora of algorithms with practical software for computing such a barcode exist~\cite{BKR14,BKRW14,dey2014computing,deSMV11,EH10,gudhi:urm}.
The same cannot be said about multi-parameter persistence modules that are finitely presented representations of $\Z^d$, $d\geq 2$.
The Krull--Schmidt theorem~\cite{Atiyah1956} asserts that a unique decomposition up to isomorphism exists for finitely presented persistence modules, but their computational aspects are not as well understood.
Recent work on the stability of approximate decompositions~\cite{Bjerkevik26}, despite the instability of exact indecomposable decompositions~\cite{BS25}, provides further motivation for studying the computational aspects of decompositions.
In this paper, we aim to address this need.

Algorithms such as Meat-Axe and its variations for decomposition of persistence modules have existed for a while in the context of algebraic computation~\cite{Holt98,Parker84}.
However, these general-purpose algorithms and their associated software are not capable of handling even data sets of modest size in TDA.
The first algorithm that addressed this issue was by Dey and Xin~\cite{DX22}.
Given a presentation of the persistence module with an $m \times n$ matrix, their algorithm exploits a generalized version of the matrix reduction technique with a time complexity of $O(N^{2\omega+1})$, where $N = m + n$ and $\omega<2.373$ is the matrix multiplication exponent.
A shortcoming of this algorithm is that it assumes distinct grading of the generators and the relations defining the input presentation.
To overcome this deficiency, Dey, Jendrysiak, and Kerber~\cite{DJK25} designed an algorithm based on the work of~\cite{DX22}.
This algorithm, which we call DJK, is not polynomial in terms of the input size $N$, but is fixed-parameter tractable in terms of $k$ where $k$ in the worst case is the maximum number of relations with the same grade.
The associated software AIDA~\cite{benchmarks_aida} shows remarkable improvement over the traditional algebraic algorithms such as Meat-Axe, in particular when $k$ is small (typically less than $10$). 
However, the exponential dependence on $k$ shows up when $k$ gets larger. 

We show that input presentations can be preprocessed with different techniques to obtain successively finer decompositions into direct summands.
These steps run in polynomial time and run fast in practice.
The smaller summands thus obtained after all preprocessing steps can be decomposed fast and independently.
For the latter step, we perform a change of basis allowing us to treat the generators as distinctly graded and perform a modification of the AIDA algorithm to compute the indecomposables in polynomial time.
This process can be described as follows and is illustrated throughout the paper using the matrix in Figure~\ref{fig:running-example}:

\begin{enumerate}
    \item We modify AIDA to process columns one at a time, rather than in batches of equal grade.
      This avoids the exponential search within each batch and produces a decomposition into direct summands in polynomial time.
    \item We take the anti-transpose of the presentation matrix of each summand and do the same as above.
      We show that this can further decompose the summands.
    \item 
      After steps $1$ and $2$, we show that summands with distinctly graded columns and rows, respectively, are indecomposables and thus are removed from further processing.
    \item We make the generators (rows) of each remaining summand distinctly graded using results from~\cite{ChistovIvanyosKarpinski1997,Linckelmann2014} and show that the procedure runs in polynomial time.
    \item At this stage, each remaining matrix has distinctly graded rows.
      We apply AIDA to its anti-transpose to obtain a total diagonalization in polynomial time.
\end{enumerate}

The entire process not only guarantees polynomial-time execution but also performs well in practice.
We provide experimental evidence where we show that our method beats the state-of-the-art software AIDA severalfold, enabling us to handle data sets that were beyond reach for decomposition in TDA.
The appendices provide additional details on minimality, implementation optimizations, and the matrix calculations in the running example.

\section{Background}
{\bf Persistence modules and presentations}:
Let $R = \field[t_1, \cdots, t_d]$ be the $d$-variate polynomial ring for some $d \in \N_+$ with $\field$ being a field. 
\begin{definition}
  A $\Z^d$-graded $R$-module (graded module or persistence module in brief) is an $R$-module $M$ that is a direct sum of $\field$-vector spaces $M_\mathbf{u}$ indexed by $\mathbf{u} \in \Z^d$, i.e. $M = \footnote{Here the two sides are equal as graded $\field$-vector spaces.}  \bigoplus_{\mathbf{u}} M_\mathbf{u}$ such that the ring action satisfies that $\forall i, \forall \mathbf{u} \in \Z^d$, $t_i \cdot M_\mathbf{u} \subseteq M_{\mathbf{u} + e_i}$, where $\{e_i\}_{i=1}^d$ is the standard basis in $\Z^d$.
\end{definition}

Throughout the paper, $d$ is fixed, modules are finitely generated and graded, presentations are finite, and all module morphisms preserve degree.
In our complexity bounds, we count field operations and arithmetic and comparisons on grade coordinates at unit cost.

\begin{definition}[Presentation]
  A \emph{(free) presentation} of a persistence module $M$ is an exact sequence
  \begin{tikzcd}[row sep=small, column sep = small]P^1 \arrow[r, "p"] & P^0 \arrow[r, two heads] & M,\end{tikzcd}
  where $P^1, P^0$ are free modules and $p$ is a presentation map. 
\end{definition}

\subsection{Decomposition}
\begin{definition}[Decomposition]
  For a finitely generated module $M$, we call $M \simeq \bigoplus M^i$ a \emph{decomposition} of $M$ into direct summands $\{M^i\}$.
  We say $M$ is \emph{indecomposable} if $M \ne 0$ and $M \simeq M^1 \oplus M^2 \implies M^1 = 0$ or $M^2 = 0$.
  By the Krull--Schmidt theorem~\cite{Atiyah1956}, there exists an essentially unique (up to permutation and isomorphism) decomposition $M \simeq \bigoplus M^i$ with every $M^i$ being indecomposable.
  We call it the \emph{indecomposable decomposition} of $M$.
\end{definition}

\begin{definition}
  Two morphisms $p:M\rightarrow N$ and $p^\prime :M^\prime \rightarrow N^\prime$ are isomorphic, denoted as $p \simeq p^\prime$, if there exist isomorphisms $q:M\rightarrow M^\prime$ and $r:N\rightarrow N^\prime$ such that the following diagram commutes:
  \begin{center}
  \begin{tikzcd}
    M \arrow[r, "p"] \arrow[d, " \overset{q}{\simeq}"' ] & N \arrow[d, "\overset{r}{\simeq}" ] \\
    M' \arrow[r, "p'"]                                   & N'
  \end{tikzcd}
  \end{center}
\end{definition}

Essentially, two isomorphic morphisms, like isomorphic modules, can be considered the same.
For two morphisms $p_1:M^1\rightarrow N^1$ and $p_2:M^2\rightarrow N^2$, there exists a canonical morphism $q:M^1\oplus M^2 \rightarrow N^1\oplus N^2, q(m_1, m_2)=(p_1 (m_1),\; p_2 (m_2))$, which is essentially uniquely determined by $p_1$ and $p_2$ and is denoted as $p_1\oplus p_2$.
We denote a trivial module by bold $\mathbf{0}$, and a trivial morphism by $\mathbb{0}: \mathbf 0 \rightarrow \mathbf 0$.
Analogous to the decomposition of a module, we can also define a decomposition of a morphism.

\begin{definition}
  A morphism $p$ is indecomposable if $p \not \simeq \mathbb{0}$ and $p \simeq p_1 \oplus p_2 \implies$ $p_1 \simeq \mathbb{0}$ or $p_2 \simeq \mathbb{0}$.
  We call $p\simeq \bigoplus p_i$ a decomposition of $p$.
  If each $p_i$ is indecomposable, we call it an \emph{indecomposable} decomposition of $p$.
\end{definition}

Like modules, morphisms have an indecomposable decomposition that is unique up to permutation and isomorphism of summands.
A presentation of $M$ is determined by the presentation map $p$ where $\cok p \simeq M$.
Presentations of a given graded module are not unique.
However, there exists an essentially unique (up to isomorphism) presentation $p$ of a graded module in the sense that any presentation $p'$ of that module can be written as $p'\simeq p\oplus p''$ with $\cok p''=\mathbf{0}$.
This unique presentation is called \emph{the minimal presentation}~\cite{DX22}.

\subsection{Graded matrices and their diagonalizations}
\label{subsec:graded-matrices}

Fixed homogeneous bases of free modules $P^1$ and $P^0$ provide a matrix form $\mathbf P$ of the presentation map $p$ with entries in $R$, which we call a \emph{presentation matrix} of $M$.
Following Dey and Xin~\cite[Section~4.1]{DX22}, we retain only the field coefficients of a presentation matrix: a nonzero entry $P_{ij}$ represents the homogeneous polynomial $P_{ij} \mathbf t^{\gr(c_j) - \gr(r_i)}$, where $\mathbf t^{\mathbf a} = t_1^{a_1} \cdots t_d^{a_d}$.
Thus, a graded matrix determines a map between graded free modules and represents its cokernel.
To develop this concept, first we introduce the notion of graded matrices and their grade-equivalents.
We use \emph{graded matrix} and \emph{presentation matrix} interchangeably.

\begin{definition}[Graded matrix]
\label{def:gradedmatrix}
  A matrix $\mathbf P \in \Mat_{m \times n}(\field)$ is graded if (i) [grade condition] every row $i$ is assigned a label called its grade $\gr(r_i) \in \mathbb{Z}^d$ and every column $j$ is assigned a grade $\gr(c_j) \in \mathbb{Z}^d$ and (ii) [admissibility condition] matrix entry $P_{ij}$ can be nonzero only if $\gr(r_i) \le \gr(c_j)$ in the standard product partial order of $\Z^d$.
\end{definition}

We order rows and columns of a graded matrix by extending their grade orders linearly, keeping equal grades consecutive.
For grades $\mathbf a,\mathbf b$, we write $\mathbf a < \mathbf b$ when $\mathbf a \le \mathbf b$ and $\mathbf a \neq \mathbf b$.

\begin{definition}[Graded equivalence]
\label{def:gradedequivalence}
  Let $\mathbf P, \mathbf Q \in \Mat_{m \times n} (\field)$ be graded matrices with the same ordered row and column grades.
  They are \emph{graded equivalent}, denoted $\mathbf P \simeq \mathbf Q$, if $\mathbf Q = \mathbf U \mathbf P \mathbf V$ for invertible matrices $\mathbf U \in \Mat_{m \times m}(\field)$ and $\mathbf V \in \Mat_{n \times n}(\field)$ satisfying $U_{ii'} = 0$ unless $\gr(r_i) \le \gr(r_{i'})$ and $V_{jj'}=0$ unless $\gr(c_j) \le \gr(c_{j'})$.
  We call $\mathbf U$ and $\mathbf V$ graded changes of basis on the rows and columns, respectively.
\end{definition}

This is the coefficient-matrix formulation of equivalence under homogeneous changes of basis in~\cite[Definition~4.1 and Section~4.1]{DX22}.
Throughout the paper, all changes of basis are understood to be graded.

We adopt the block and diagonalization terminology of Dey and Xin~\cite[Section~4]{DX22}.
Write $[m] = \{1, \ldots, m\}$, with $[0] = \varnothing$.
An \emph{index block} of an $m \times n$ matrix is a pair $B = [I, J]$ with $I \subseteq [m]$ and $J \subseteq [n]$, and $\BRow(B) := I$, $\BCol(B) := J$.
The corresponding \emph{block} $\mathbf P|_B$ is the submatrix on these rows and columns, equipped with their inherited grades.
An index block is nonempty if $[I, J] \neq [\varnothing, \varnothing]$; in particular, one of its two index sets may be empty.

\begin{definition}[Diagonalization and total diagonalization]
\label{def:diagonalization}
  A \emph{diagonalization} of a graded matrix $\mathbf P$ is a graded-equivalent matrix $\mathbf Q$ together with nonempty index blocks $B_\ell = [I_\ell, J_\ell]$, $1 \le \ell \le s$, such that $[m] = \bigsqcup_{\ell=1}^s I_\ell$, $[n] = \bigsqcup_{\ell=1}^s J_\ell$, and every nonzero entry of $\mathbf Q$ lies in one of these blocks.
  Writing $\mathbf Q_\ell = \mathbf Q|_{B_\ell}$, we denote this diagonalization by $\mathbf Q = \bigoplus_{\ell=1}^s \mathbf Q_\ell$, or by $\diag(\mathbf Q_1, \ldots, \mathbf Q_s)$ after grouping rows and columns block by block.
  \[
    \mathbf{Q}=
    \left[
    \begin{array}{c c c c}
    \mathbf{Q}_1 & 0 &\cdots & 0 \\
    0 & \mathbf{Q}_2 &  \cdots & 0\\
    \vdots & \vdots & \ddots & \vdots \\
    0 & 0 &\cdots & \mathbf{Q}_s
    \end{array}
    \right]
  \]
  A nonempty graded matrix is \emph{indecomposable} if it admits no diagonalization into two or more nonempty blocks.
  The diagonalization is \emph{total} if every $\mathbf Q_\ell$ is indecomposable.
\end{definition}

In particular, a matrix with no columns has a total diagonalization consisting of one $1\times 0$ block for each row.
We call a block of this form a \emph{free block}.
It represents a free persistence module generated by a single generator with the grade of that row.

An important property of a persistence module $M$ is that a decomposition of its presentation $p$ corresponds to a decomposition of $M$ itself.
The decomposition of $p$ can be computed by \emph{diagonalizing} its presentation matrix $\mathbf P$.
The following result is from~\cite{DX22} and its correction in~\cite{DJK25}.

\begin{theorem} \label{thm:decomposition_correspondence}
  Let $p: P^1\rightarrow P^0$ be a presentation of a persistence module $M$, with matrix $\mathbf P$:
  \begin{enumerate}
    \item A diagonalization of the presentation matrix $\mathbf P \simeq \bigoplus {\mathbf P}_{i}$ induces a decomposition of the persistence module $M\simeq\bigoplus M^i$;
    \item Conversely, a decomposition $M \simeq \bigoplus M^i$ corresponds to a diagonalization $\mathbf P \simeq \bigoplus {\mathbf P}_{i}$.
  \end{enumerate}
\end{theorem}

By Theorem~\ref{thm:decomposition_correspondence}, computing the indecomposable decomposition of a module given by a minimal presentation is equivalent to computing a total diagonalization of its graded presentation matrix.
We therefore formulate the decomposition algorithms below entirely in terms of graded matrices.

\subsection{Minimality}
\begin{definition}[Semi column-minimal matrix]
  A graded matrix $\mathbf P$ is \emph{semi column-minimal} if no graded column change of basis $\mathbf V$ exists so that $\mathbf P \mathbf V$ has a zero column.
\end{definition}

Since left multiplication by an invertible matrix preserves zero columns, $\mathbf P$ is semi column-minimal if and only if no matrix graded equivalent to $\mathbf P$ has a zero column.
Equivalently, the columns minimally generate the image of the presentation map.

For $d = 2$, semi column-minimality agrees with the notion of \emph{semi minimality} used by Lesnick and Wright~\cite[Section~4]{lesnickwright}.
Their semi minimal presentations are isomorphic to a direct sum of a minimal presentation and maps of the form $G \xrightarrow{\id_G} G$, where $G$ is graded free.
We use the term \emph{semi column-minimality} for the above matrix condition in any number of parameters.

\begin{definition}[Row-minimal matrix]
  A graded matrix $\mathbf P$ is \emph{row-minimal} if $P_{ij} = 0$ whenever $\gr(r_i) = \gr(c_j)$.
\end{definition}

Equivalently, the images of the row generators minimally generate the presented module.
Row-minimal presentations are isomorphic to a direct sum of a minimal presentation and maps of the form $G \xrightarrow{} 0$, where $G$ is graded free.

\begin{definition}[Minimal matrix]
  A graded matrix $\mathbf P$ is \emph{minimal} if it is both semi column-minimal and row-minimal.
\end{definition}

These two conditions express minimality of the corresponding presentation: the relations minimally generate the image of the presentation map, and the generators minimally generate its cokernel (Appendix~\ref{app:row-minimality}).

\begin{remark}
\label{rmk:total_decomposition_correspondence}
  In practice, we might be given a presentation which is not necessarily minimal.
  One way to handle this case is to compute the minimal presentation of the given presentation first.
  For 2-parameter modules, this can be done by the algorithm in~\cite{lesnickwright}.
\end{remark}

\paragraph*{Running example.}
We use the following minimal graded matrix $\mathbf P$ over $\mathbb F_2$ throughout the paper to illustrate the constructions.
In the algorithmic steps, we follow the pseudocode without implementation optimizations and specify the block-processing order and admissible operations used; these choices need not coincide with those of the implementation.
Rows and columns are indexed starting at $1$.

\begin{figure}[htbp]
  \centering
  \setlength{\arraycolsep}{3.5pt}
  $
  \begin{array}{|l|cccccc|}
    \hline
    \mathbf P & (0,2) & (1,3) & (2,2) & (2,2) & (2,2) & (3,1) \\
    \hline
    (0,1) & 1 & 1 & 0 & 0 & 0 & 0 \\
    (0,1) & 0 & 1 & 0 & 0 & 0 & 0 \\
    (0,1) & 0 & 1 & 0 & 1 & 0 & 1 \\
    (1,0) & 0 & 0 & 1 & 1 & 1 & 0 \\
    (1,1) & 0 & 1 & 1 & 0 & 0 & 1 \\
    \hline
  \end{array}
  $
  \caption{The $5 \times 6$ minimal graded matrix $\mathbf P$ over $\mathbb F_2$.}
\label{fig:running-example}
\end{figure}

\section{Polynomial-time diagonalization}
\label{sec:poly-time-diagonalization}

In this section, we develop polynomial-time procedures for computing diagonalizations that need not be total.
We first exploit the column grades and then adapt the approach to row grades using graded anti-transpose.
The resulting blocks can be diagonalized independently by the algorithm of Dey, Jendrysiak, and Kerber~\cite{DJK25} to obtain a total diagonalization, but this refinement does not carry a polynomial-time guarantee.
To achieve such a guarantee, we show how the row grades can be made distinct in polynomial time (Section~\ref{sec:distinct-row-grades}) and then apply the decomposition algorithm of~\cite{DJK25} to the anti-transpose, which now runs in polynomial time.

\subsection{Diagonalization via column grades}
\label{subsec:DJKF}

Let $\mathbf P$ be a minimal $m \times n$ graded matrix and $N = m + n$.
We denote the maximum multiplicity of its column grades by $k$.
If the column grades are distinct, DJK computes a total diagonalization of $\mathbf P$ in polynomial time, even if row grades repeat.
We obtain a polynomial-time diagonalization procedure for arbitrary column-grade multiplicities by processing each column as a separate batch.

In~\cite{DX22}, Dey and Xin introduced a routine called \textsc{BlockReduce}, which was generalized in~\cite{DJK25} to allow repeated grades.
Suppose the first $j-1$ columns have been diagonalized into a collection of blocks.
For a chosen block, \textsc{BlockReduce} attempts to clear the entries of column $j$ on its rows by solving the linear system of admissible row and column additions in~\cite[Section~3, Eq.~(1)]{DJK25}.
If successful, it changes $\mathbf P$ in place, preserving the first $j-1$ columns and the entries of column $j$ on all other blocks.
Unprocessed columns may change.
Otherwise, it reports failure and leaves $\mathbf P$ unchanged.
These preservation properties follow directly from the equations defining \textsc{BlockReduce}, without assuming that the current blocks are indecomposable.

Algorithm~\ref{alg:DJKF} (DJKF) follows the procedure \textsc{TotDiagonalize} in~\cite{DX22}, with \textsc{BlockReduce} replaced by this generalization.
The pseudocode omits the implementation optimizations described in~\cite[Section~4]{DJK25}, which we use in our experiments.
The resulting coarse diagonalization can depend on these choices and on the block-processing order.

\begin{algorithm}[htbp]
  \caption{DJKF}
  \label{alg:DJKF}
  \Input{A minimal graded matrix $\mathbf P$}
  \Output{A diagonalization of $\mathbf P$}

  $\mathcal B^{(0)} \gets
    \{B_i^{(0)} := [\{i\}, \emptyset] \mid i \in [m]\}$\;
  \For{$j \gets 1$ \KwTo $n$}{
    $B_0^{(j)} \gets [\emptyset, \{j\}]$\;
    \For{$B_i^{(j-1)} \in \mathcal B^{(j-1)}$}{
      $T \gets
        [\BRow(B_i^{(j-1)}),
        [j] \setminus \BCol(B_i^{(j-1)})]$\;
      \eIf{\textsc{BlockReduce}$(\mathbf P, T)$ succeeds}{
        $B_i^{(j)} \gets B_i^{(j-1)}$\;
      }{
        $B_i^{(j)} \gets
          [\BRow(B_i^{(j-1)}) \cup \BRow(B_0^{(j)}),
          \BCol(B_i^{(j-1)}) \cup \BCol(B_0^{(j)})]$\;
      }
    }
    $\mathcal B^{(j)} \gets \{B_i^{(j)}\}$
      with all blocks whose column set contains $j$
      merged as one block\;
  }
  Write $\mathcal B^{(n)} = \{B_1,\ldots,B_s\}$\;
  \KwRet{$\diag(\mathbf P|_{B_1}, \ldots, \mathbf P|_{B_s})$}\;
\end{algorithm}

\begin{theorem}
\label{thm:DJKF}
  DJKF computes a diagonalization of a minimal graded matrix $\mathbf P$ in $O(N^{2\omega+1})$ time.
  Totally diagonalizing each resulting block produces a total diagonalization of $\mathbf P$.
\end{theorem}

\begin{proof}
  We maintain the invariant that, after processing the first $j$ columns, their submatrix is block diagonal and the entire current matrix is graded equivalent to $\mathbf P$.

  The invariant holds initially, with one block per row and no processed columns.
  Suppose it holds after $j-1$ columns.
  Each successful \textsc{BlockReduce} call uses admissible invertible changes of basis, preserves the previously processed submatrix, and leaves the entries of the new column on other blocks unchanged.
  Thus, later calls preserve the zeros obtained by earlier successful calls.
  Failed calls leave the matrix unchanged.
  Merging the blocks on which the new column remains nonzero therefore gives a block diagonal submatrix on the first $j$ columns.
  Semi column-minimality ensures that the new column does not become zero, so there is at least one such block.
  The invariant therefore holds after this step.
  After all columns have been processed, the result is a diagonalization of $\mathbf P$.

  The bound follows from the linear-system size and running-time analysis in~\cite[Proposition~14 and proof of Theorem~18]{DJK25} with every batch having size one.

  Since $\mathbf P$ is minimal, each resulting block is minimal.
  Totally diagonalizing each resulting block therefore gives a diagonalization of $\mathbf P$ into indecomposable blocks, hence a total diagonalization.
\end{proof}

If DJK is subsequently applied to each block, its running time depends on the maximum column-grade multiplicity within that block.
These multiplicities can be smaller than $k$, making DJKF useful as a preprocessing step even when its diagonalization is not total.

\paragraph*{Running example continued.}
We apply DJKF to the matrix $\mathbf P$ in Figure~\ref{fig:running-example}.
Column $1$ has a single nonzero entry, so after the first iteration the blocks are $[\{1\},\{1\}]$ and $[\{i\},\emptyset]$ for $2\leq i\leq 5$.

In the second iteration, we visit the blocks meeting column $2$ in the order of their row indices $1,5,3,2$.
For the first block, the addition $c_2\gets c_2+c_1$ clears $P_{1,2}$.
The entry in row $5$ cannot be cleared.
We then perform $r_3\gets r_3+r_2$ and $r_2\gets r_2+r_5$, leaving column $2$ supported only in row $5$.
Thus column $2$ joins the block containing row $5$.

No further additions are made.
Processing the rest of the matrix merges all rows and columns outside block $[\{1\},\{1\}]$ into one block.
The resulting diagonalization has the two blocks shown in Figure~\ref{fig:running-example-djkf}.

\begin{figure}[htbp]
  \centering
  \resizebox{\linewidth}{!}{%
  \begin{tikzpicture}
    \def\rowstrut{\rule[-0.8ex]{0pt}{3ex}}
    \setlength{\arraycolsep}{3pt}
    \renewcommand{\arraystretch}{1}

    \node[inner sep=0pt, outer sep=0pt] (input) at (0,0) {$
      \begin{array}{|l|cccccc|}
        \hline
        \rowstrut\mathbf P
          & (0,2) & (1,3) & (2,2) & (2,2) & (2,2) & (3,1) \\
        \hline
        \rowstrut(0,1) & 1 & 1 & 0 & 0 & 0 & 0 \\
        \rowstrut(0,1) & 0 & 1 & 0 & 0 & 0 & 0 \\
        \rowstrut(0,1) & 0 & 1 & 0 & 1 & 0 & 1 \\
        \rowstrut(1,0) & 0 & 0 & 1 & 1 & 1 & 0 \\
        \rowstrut(1,1) & 0 & 1 & 1 & 0 & 0 & 1 \\
        \hline
      \end{array}
    $};

    \coordinate (c1) at
      ($(input.north west)!0.214286!(input.north east)+(0,4pt)$);
    \coordinate (c2) at
      ($(input.north west)!0.357143!(input.north east)+(0,4pt)$);

    \coordinate (r2) at
      ($(input.north west)!0.416667!(input.south west)+(-4pt,0)$);
    \coordinate (r3) at
      ($(input.north west)!0.583333!(input.south west)+(-4pt,0)$);
    \coordinate (r5) at
      ($(input.north west)!0.916667!(input.south west)+(-4pt,0)$);

    \draw[->, thick, black, dashed]
      (c1) .. controls +(0,18pt) and +(0,18pt) ..
      node[midway, fill=white, inner sep=1pt,
           font=\scriptsize, text=black] {1}
      (c2);

    \draw[->, thick, black, dashed]
      (r2) .. controls +(-14pt,0) and +(-14pt,0) ..
      node[midway, fill=white, inner sep=1pt,
           font=\scriptsize] {2}
      (r3);

    \draw[->, thick, black, dashed]
      (r5) .. controls +(-36pt,0) and +(-36pt,0) ..
      node[midway, fill=white, inner sep=1pt,
           font=\scriptsize] {3}
      (r2);

    \node[anchor=west, inner sep=0pt]
      (transition) at ($(input.east)+(8pt,0)$)
      {$\xrightarrow{\mathrm{DJKF}}$};

    \node[anchor=west, inner sep=0pt, outer sep=0pt]
      at ($(transition.east)+(8pt,0)$) {$
      \begin{array}{|l|cccccc|}
        \hline
        \rowstrut\simeq\mathbf P
          & (0,2) & (1,3) & (2,2) & (2,2) & (2,2) & (3,1) \\
        \hline
        \rowstrut(0,1)
          & \lrcell 1 & 0 & 0 & 0 & 0 & 0 \\
        \rowstrut(0,1)
          & 0 & \lbcell 0 & \lbcell 1
              & \lbcell 0 & \lbcell 0 & \lbcell 1 \\
        \rowstrut(0,1)
          & 0 & \lbcell 0 & \lbcell 0
              & \lbcell 1 & \lbcell 0 & \lbcell 1 \\
        \rowstrut(1,0)
          & 0 & \lbcell 0 & \lbcell 1
              & \lbcell 1 & \lbcell 1 & \lbcell 0 \\
        \rowstrut(1,1)
          & 0 & \lbcell 1 & \lbcell 1
              & \lbcell 0 & \lbcell 0 & \lbcell 1 \\
        \hline
      \end{array}
    $};
  \end{tikzpicture}%
  }
  \caption{The first DJKF call.
    The numbered arrows show the additions $c_2 \gets c_2 + c_1$, $r_3 \gets r_3 + r_2$, and $r_2 \gets r_2 + r_5$, performed in that order during the second iteration.
    Colors indicate the blocks returned after all six iterations.
  }
\label{fig:running-example-djkf}
\end{figure}

The red block in Figure~\ref{fig:running-example-djkf} has only one column, so its column grades are distinct.
It is therefore indecomposable by Theorem~\ref{thm:distill}.
We set it aside and denote the remaining blue block by $\mathbf B$.

\subsection{Diagonalization via row grades}
\label{subsec:ADJKF}

We now use row grades to obtain a polynomial-time diagonalization.
For this we need the notion of a graded anti-transpose of a matrix:

\begin{definition}
\label{def:anti-transpose}
  Let $\mathbf P$ be an $m \times n$ graded matrix with row grades $\gr(r_1), \ldots, \gr(r_m)$ and column grades $\gr(c_1), \ldots, \gr(c_n)$.
  Its \emph{graded anti-transpose} is the $n \times m$ graded matrix $\mathbf{P}^\vee$ defined by $P^\vee_{i j} = P_{m + 1 - j, n + 1 - i}$, with column grades $-\gr(r_m), \ldots, -\gr(r_1)$ and row grades $-\gr(c_n), \ldots, -\gr(c_1)$.
\end{definition}

The admissibility condition is preserved because $\gr(r_i) \le \gr(c_j) \Longleftrightarrow -\gr(c_j) \le -\gr(r_i)$.
Reversing the order and negating the grades preserves our ordering convention: row and column grades of $\mathbf P^\vee$ follow linear extensions, with equal grades consecutive.

Anti-transposition allows us to apply DJKF with the roles of rows and columns exchanged.
However, DJK assumes a minimal presentation~\cite[Definition~11 and Theorem~18]{DJK25}, and DJKF retains this assumption.
Although anti-transposition preserves row-minimality, it need not preserve semi column-minimality: for example, a zero row of $\mathbf P$ becomes a redundant column of $\mathbf P^\vee$.
We therefore eliminate redundant columns before applying DJKF.
The following lemma relates redundant columns of $\mathbf P^\vee$ to free blocks of $\mathbf P$.

\begin{lemma}
\label{lemma:dual-minimization}
  Let $\mathbf P$ be a minimal graded matrix.
  Suppose that a change of column basis transforms $\mathbf P^\vee$ into a matrix whose nonzero columns form a semi column-minimal matrix $\mathbf Q$.
  Let $\alpha_1, \ldots, \alpha_s$ be the grades of the zero columns, where $s = 0$ if there are none.
  Then $\mathbf Q$ and $\mathbf Q^\vee$ are minimal, and $\mathbf P$ admits the diagonalization $\diag(\mathbf F_1, \ldots, \mathbf F_s, \mathbf Q^\vee)$, where $\mathbf F_i$ is a free block with row grade $-\alpha_i$.
\end{lemma}

\begin{proof}
  Row-minimality is preserved by graded anti-transposition and graded column changes of basis.
  Hence $\mathbf Q$ is row-minimal and, by assumption, semi column-minimal, so it is minimal.
  Let $\mathbf V$ be the assumed change of column basis.
  Anti-transposing $\mathbf P^\vee \mathbf V$ gives $\mathbf V^\vee \mathbf P$.
  Its zero rows yield the free blocks $\mathbf F_1, \ldots, \mathbf F_s$, and its remaining rows form $\mathbf Q^\vee$.
  This gives the claimed diagonalization, whose blocks are minimal because $\mathbf P$ is minimal.
\end{proof}

\begin{lemma}
\label{lemma:corresponding-total-diag}
  Let $\mathbf Q$ be a graded matrix such that both $\mathbf Q$ and $\mathbf Q^\vee$ are minimal.
  If $\diag(\mathbf Q_1, \ldots, \mathbf Q_\ell)$ is a diagonalization of $\mathbf Q$, then $\diag(\mathbf Q_\ell^\vee, \ldots, \mathbf Q_1^\vee)$ is a diagonalization of $\mathbf Q^\vee$.
  Moreover, one diagonalization is total if and only if the other is.
\end{lemma}

\begin{proof}
  The identity $(\mathbf U \mathbf Q \mathbf V)^\vee = \mathbf V^\vee \mathbf Q^\vee \mathbf U^\vee$ shows that anti-transposition carries changes of basis to changes of basis and reverses the order of the blocks.
  If a block $\mathbf Q_i^\vee$ admits a further diagonalization, anti-transposing it gives a further diagonalization of $\mathbf Q_i$.
  The converse follows in the same way, since $(\mathbf Q^\vee)^\vee = \mathbf Q$.
\end{proof}

These lemmas give the following algorithm, ADJKF (Algorithm~\ref{alg:ADJKF}).
Given an $m \times n$ minimal graded matrix $\mathbf P$, it first eliminates redundant columns of $\mathbf P^\vee$, obtaining a minimal matrix $\mathbf Q$.
Reducing each column by earlier columns in its downset takes $O(N^{\omega+1})$ operations, where $N=m+n$.
Let $\alpha_1,\ldots,\alpha_s$ be the grades of the removed columns.
By Lemma~\ref{lemma:dual-minimization}, these correspond to free blocks $\mathbf F_1,\ldots,\mathbf F_s$ of $\mathbf P$, where $\mathbf F_i$ has row grade $-\alpha_i$.
ADJKF then applies DJKF to $\mathbf Q$.
Denoting the resulting diagonalization by $\diag(\mathbf Q_1, \ldots, \mathbf Q_\ell)$, ADJKF returns $\diag(\mathbf F_1, \ldots, \mathbf F_s, \mathbf Q_\ell^\vee, \ldots, \mathbf Q_1^\vee)$.
By Lemmas~\ref{lemma:dual-minimization} and~\ref{lemma:corresponding-total-diag}, this is a diagonalization of $\mathbf P$.

\begin{algorithm}[htbp]
  \caption{ADJKF}
  \label{alg:ADJKF}
  \Input{A minimal $m\times n$ graded matrix $\mathbf P$}
  \Output{A diagonalization of $\mathbf P$}

  Form $\mathbf P^\vee$, with columns $c_1,\ldots,c_m$\;
  \For{$j\gets1$ \KwTo $m$}{
    \If{$c_j\in\operatorname{span}\{c_i\mid i<j,\ \gr(c_i)\leq\gr(c_j)\}$}{
      Clear $c_j$ by additions of these earlier columns\;
    }
  }
  Let $\alpha_1,\ldots,\alpha_s$ be the grades of the zero columns\;
  Remove the zero columns from $\mathbf P^\vee$\;
  $\diag(\mathbf Q_1,\ldots,\mathbf Q_\ell)\gets\textsc{DJKF}(\mathbf P^\vee)$\;
  Let $\mathbf F_i$ be a free block with row grade $-\alpha_i$ for each $i\in[s]$\;
  \KwRet{$\diag(\mathbf F_1,\ldots,\mathbf F_s,\mathbf Q_\ell^\vee,\ldots,\mathbf Q_1^\vee)$}\;
\end{algorithm}

\begin{theorem}
\label{thm:ADJKF}
  ADJKF computes a diagonalization of $\mathbf P$ using $O(N^{2\omega + 1})$ field operations and grade comparisons.
  If $\mathbf P$ has distinct row grades, ADJKF returns a total diagonalization.
\end{theorem}

\begin{proof}
  Each column addition is admissible and leaves the other columns unchanged.
  The remaining nonzero columns are semi column-minimal.
  Indeed, otherwise some remaining column would be a linear combination of other remaining columns of no greater grade.
  Solving this dependence for the last participating column would express it using earlier columns of no greater grade, so it would have been cleared when processed, a contradiction.
  Correctness then follows from Lemmas~\ref{lemma:dual-minimization} and~\ref{lemma:corresponding-total-diag}.
  Column minimization takes $O(N^{\omega+1})$ operations, and the subsequent DJKF call takes $O(N^{2\omega+1})$ by Theorem~\ref{thm:DJKF}.
  If $\mathbf P$ has distinct row grades, the minimized anti-transpose has distinct column grades, so DJKF coincides with DJK and returns a total diagonalization.
  Anti-transposing its blocks and adding back the recorded free blocks preserves totality.
\end{proof}

If the matrix $\mathbf Q$ obtained by removing redundant columns from $\mathbf P^\vee$ has distinct column grades, the resulting diagonalization is total.
In particular, this holds if $\mathbf P$ has distinct row grades.
If $\mathbf P^\vee$ is known to be minimal in advance, the initial column-minimization step may be omitted.

\paragraph*{Running example continued.}
We next apply ADJKF to the remaining blue block $\mathbf B$ in Figure~\ref{fig:running-example-djkf}.
Its graded anti-transpose $\mathbf B^\vee$ is already minimal, so we apply DJKF directly, as shown in Figure~\ref{fig:running-example-adjkf}.
After processing its first column, the rows $\{1,4,5\}$ belong to one block, while rows $2$ and $3$ remain free.
For the second column, we visit these blocks in the order $\{3\}$, $\{2\}$, $\{1,4,5\}$.
The additions $r_3 \gets r_3 + r_2$ and $r_4 \gets r_4 + r_2$ leave the second column supported only in row $2$.
No further additions are made.
Processing the rest of the columns merges blocks with row sets $\{3\}$ and $\{1,4,5\}$.

\begin{figure}[htbp]
  \centering
  \resizebox{\linewidth}{!}{%
  \begin{tikzpicture}
    \def\rowstrut{\rule[-0.8ex]{0pt}{3ex}}
    \setlength{\arraycolsep}{3pt}
    \renewcommand{\arraystretch}{1}

    \node[inner sep=0pt, outer sep=0pt] (input) at (0,0) {$
      \begin{array}{|l|cccc|}
        \hline
        \rowstrut\mathbf B^\vee
          & (-1,-1) & (-1,0) & (0,-1) & (0,-1) \\
        \hline
        \rowstrut(-3,-1) & 1 & 0 & 1 & 1 \\
        \rowstrut(-2,-2) & 0 & 1 & 0 & 0 \\
        \rowstrut(-2,-2) & 0 & 1 & 1 & 0 \\
        \rowstrut(-2,-2) & 1 & 1 & 0 & 1 \\
        \rowstrut(-1,-3) & 1 & 0 & 0 & 0 \\
        \hline
      \end{array}
    $};

    \coordinate (r2) at
      ($(input.north west)!0.416667!(input.south west)+(-4pt,0)$);
    \coordinate (r3) at
      ($(input.north west)!0.583333!(input.south west)+(-4pt,0)$);
    \coordinate (r4) at
      ($(input.north west)!0.75!(input.south west)+(-4pt,0)$);

    \draw[->, thick, black, dashed]
      (r2) .. controls +(-14pt,0) and +(-14pt,0) ..
      node[midway, fill=white, inner sep=1pt,
           font=\scriptsize] {1}
      (r3);

    \draw[->, thick, black, dashed]
      (r2) .. controls +(-36pt,0) and +(-36pt,0) ..
      node[midway, fill=white, inner sep=1pt,
           font=\scriptsize] {2}
      (r4);

    \node[anchor=west, inner sep=0pt]
      (transition) at ($(input.east)+(8pt,0)$)
      {$\xrightarrow{\mathrm{DJKF}}$};

    \node[anchor=west, inner sep=0pt, outer sep=0pt]
      at ($(transition.east)+(8pt,0)$) {$
      \begin{array}{|l|cccc|}
        \hline
        \rowstrut\simeq\mathbf B^\vee
          & (-1,0) & (-1,-1) & (0,-1) & (0,-1) \\
        \hline
        \rowstrut(-2,-2)
          & \lpcell 1 & 0 & 0 & 0 \\
        \rowstrut(-3,-1)
          & 0 & \lbcell 1 & \lbcell 1 & \lbcell 1 \\
        \rowstrut(-2,-2)
          & 0 & \lbcell 0 & \lbcell 1 & \lbcell 0 \\
        \rowstrut(-2,-2)
          & 0 & \lbcell 1 & \lbcell 0 & \lbcell 1 \\
        \rowstrut(-1,-3)
          & 0 & \lbcell 1 & \lbcell 0 & \lbcell 0 \\
        \hline
      \end{array}
    $};
  \end{tikzpicture}%
  }
  \caption{DJKF applied to $\mathbf B^\vee$.
    The numbered arrows indicate $r_3 \gets r_3 + r_2$ and $r_4 \gets r_4 + r_2$, performed in that order during the second iteration.
    The output rows and columns are reordered as $(2,1,3,4,5)$ and $(2,1,3,4)$, respectively, to group the resulting blocks diagonally.
  }
\label{fig:running-example-adjkf}
\end{figure}

The purple block in Figure~\ref{fig:running-example-adjkf} has only one column, so its column grades are distinct.
It is therefore indecomposable by Theorem~\ref{thm:distill}, and its anti-transpose is indecomposable by Lemma~\ref{lemma:corresponding-total-diag}.
We set this summand aside.
Anti-transposing the remaining blue block gives the matrix $\mathbf C$ in Figure~\ref{fig:running-example-remaining}.

\begin{figure}[htbp]
  \centering
  \setlength{\arraycolsep}{3.5pt}
  $
  \begin{array}{|l|cccc|}
    \hline
    \mathbf C & (1,3) & (2,2) & (2,2) & (3,1) \\
    \hline
    (0,1) & 0 & 1 & 0 & 1 \\
    (0,1) & 0 & 0 & 1 & 1 \\
    (1,1) & 1 & 1 & 0 & 1 \\
    \hline
  \end{array}
  $
  \caption{The remaining block after preprocessing.}
\label{fig:running-example-remaining}
\end{figure}

\section{Making generators distinctly graded}
\label{sec:distinct-row-grades}

Section~\ref{subsec:ADJKF} shows that ADJKF computes a total diagonalization when the row grades are distinct.
We now reduce the general case to this setting by changing the generator basis within equal-grade groups and then refining the grading.
The refinement changes the represented module, but preserves its indecomposable decomposition under restoration of the original grades.
Throughout this section, $\mathbf P$ is a minimal $m\times n$ graded matrix presenting $M$.
We retain the notation $r_i$ and $c_j$ for its rows and columns, and abbreviate their grades by $\mathbf g_i=\gr(r_i)$ and $\mathbf h_j=\gr(c_j)$.

\begin{theorem}
\label{thm:distinct-row-grades}
  From $\mathbf P$ one can construct a minimal graded matrix $\widetilde{\mathbf P}$ of the same dimensions, an invertible matrix $\mathbf Q$ supported within equal-grade row groups, and a restoration map $\rho$ on the refined row and column grades, with the following properties.
  \begin{enumerate}
    \item The row grades of $\widetilde{\mathbf P}$ are distinct.
      The equal-grade column groups, comparisons between distinct original row grades, all column-grade comparisons, and all row-to-column comparisons are preserved.
    \item Restoring the row and column grades of $\widetilde{\mathbf P}$ gives $\mathbf Q^{-1} \mathbf P$.
    \item Restoring the row and column grades in any total diagonalization of $\widetilde{\mathbf P}$ gives a total diagonalization of $\mathbf P$.
\end{enumerate}
Over a fixed finite field, this construction takes deterministic polynomial time and polynomial space, with the explicit bounds of Theorem~\ref{thm:generator-complexity} in Section~\ref{subsec:GD-complexity}.
\end{theorem}

We prove the theorem below.
Its algebraic assertions hold over any field; the computational assertion uses a finite-dimensional algebra algorithm over a fixed finite field.
If the row grades are already distinct, we return $\widetilde{\mathbf P}=\mathbf P$, and the identity restoration map.
This also handles the empty minimal presentation, so we assume below that $m>0$.

\subsection{Compatible endomorphisms and their equal-grade action}
\label{subsec:generator-top}

Let $P^1\stackrel{p}\longrightarrow P^0\twoheadrightarrow M$ be a minimal presentation represented by $\mathbf P$.
Let $\operatorname{End}_{R,0}(M)$ denote the algebra of degree-zero $R$-linear endomorphisms of $M$.

Since $P^1$ is graded free, a degree-zero endomorphism $u:P^0\to P^0$ induces an endomorphism of $M$ if and only if \eqref{eq:generator-endomorphism-diagram} commutes for some degree-zero maps $v$ and $\bar u$:
\begin{equation}
\label{eq:generator-endomorphism-diagram}
  \begin{tikzcd}[column sep=large, row sep=large]
    P^1 \arrow[r, "p"] \arrow[d, "v"']
      & P^0 \arrow[r, two heads] \arrow[d, "u"]
      & M \arrow[r] \arrow[d, "\bar u"]
      & 0 \\
    P^1 \arrow[r, "p"]
      & P^0 \arrow[r, two heads]
      & M \arrow[r]
      & 0
  \end{tikzcd}
\end{equation}
Equivalently, $u$ preserves $\im p$.
Writing $\mathbf U$ and $\mathbf V$ for the coefficient matrices of $u$ and $v$, respectively, this condition is
\begin{equation}
\label{eq:generator-compatible}
  \mathbf U \mathbf P = \mathbf P \mathbf V,
  \qquad
  U_{ii'}=0\ \text{unless }\mathbf g_i \leq \mathbf g_{i'},
  \qquad
  V_{jj'}=0\ \text{unless }\mathbf h_j \leq \mathbf h_{j'}.
\end{equation}
Define the (unital) algebra of compatible generator endomorphisms by
\[
  \mathcal E =
  \{\mathbf U \in \Mat_{m \times m }(\field) \mid
  \text{there exists $\mathbf V$ satisfying \eqref{eq:generator-compatible}\}}.
\]
Observe that $\mathcal E$ is an algebra because $\mathbf I_m \in \mathcal E$, and if $\mathbf U_1, \mathbf U_2 \in \mathcal E$, then $\mathbf U_1 \mathbf U_2 \in \mathcal E$, $\mathbf U_1 + \mathbf U_2 \in \mathcal E$.
We obtain a basis of $\mathcal E$ by solving~\eqref{eq:generator-compatible}, taking the $\mathbf U$ components, and removing linear dependencies.
This linear system has at most $m^2 +n^2$ variables and $m n$ scalar equations.

Let $\Gamma$ be the set of distinct row grades, and let $m_{\mathbf g}$ be the multiplicity of $\mathbf g \in \Gamma$.
Since every $\mathbf U\in\mathcal E$ is block upper triangular (Section~\ref{subsec:graded-matrices}), projection onto the diagonal equal-grade blocks defines an algebra homomorphism
\begin{equation}
\label{eq:generator-top-algebra}
  \pi:\mathcal E\longrightarrow
  \prod_{\mathbf g \in \Gamma} \Mat_{m_{\mathbf g} \times m_{\mathbf g}}(\field),
  \qquad
  \pi(\mathbf U) = (\mathbf U_{\mathbf g\mathbf g})_{\mathbf g \in \Gamma},
  \qquad
  \mathcal T = \pi(\mathcal E).
\end{equation}
We regard elements of $\mathcal T$ as block diagonal $m \times m$ matrices.
Consider the diagram in~\eqref{eq:generator-endomorphism-diagram}.
Sending $\mathbf U$ to the induced endomorphism $\bar u$ defines a homomorphism $\theta:\mathcal E\to\operatorname{End}_{R,0} (M)$.

\begin{lemma}
\label{lem:generator-top-nilpotent}
  The ideal $\mathcal I = \Ker \pi$ satisfies $\mathcal I^{|\Gamma|} = 0$.
  The homomorphism $\theta$ is surjective and $\Ker \theta \subseteq \mathcal I$.
\end{lemma}

\begin{proof}
  Every matrix in $\mathcal I$ has only strictly grade-lowering blocks.
  A nonzero entry in a product of $|\Gamma|$ such matrices would require a strictly decreasing chain of $|\Gamma| + 1$ row grades, which is impossible.

  Every degree-zero endomorphism of $M$ lifts along $P^0 \twoheadrightarrow M$ because $P^0$ is graded free, and the lift preserves $\im p$.
  This proves surjectivity of $\theta$.
  If $\mathbf U \in \Ker \theta$, the corresponding generator endomorphism sends each generator into $\im p$.
  By row-minimality, a homogeneous element of $\im p$ of grade $\mathbf g$ involves only generators of grades strictly smaller than $\mathbf g$.
  Thus all equal-grade blocks of $\mathbf U$ are zero, so $\mathbf U \in \mathcal I$.
\end{proof}

\paragraph*{Running example continued.}
For the matrix $\mathbf C$ in Figure~\ref{fig:running-example-remaining}, the admissible pairs satisfying $\mathbf U\mathbf C=\mathbf C\mathbf V$ are precisely
\begingroup
\renewcommand{\kbldelim}{(}
\renewcommand{\kbrdelim}{)}
\[
\mathbf U =
\kbordermatrix{
        & (0,1) & (0,1) & (1,1) \\
  (0,1) & a     & 0     & 0     \\
  (0,1) & b     & a+b   & 0     \\
  (1,1) & 0     & 0     & a
},
\qquad
\mathbf V =
\kbordermatrix{
        & (1,3) & (2,2) & (2,2) & (3,1) \\
  (1,3) & a     & 0     & 0     & 0     \\
  (2,2) & 0     & a     & 0     & 0     \\
  (2,2) & 0     & b     & a+b   & 0     \\
  (3,1) & 0     & 0     & 0     & a
},
\]
\endgroup
where $a,b\in\mathbb F_2$.
The calculation is detailed in Appendix~\ref{app:example-calculations}.
Since every such $\mathbf U$ is supported within equal-grade blocks, $\pi(\mathbf U)=\mathbf U$ and
\begin{align*}
  \mathcal T
  &=
  \left\{
  \begin{pmatrix}
    a & 0 & 0\\
    b & a+b & 0\\
    0 & 0 & a
  \end{pmatrix}
  \;\middle|\;
  a,b\in\mathbb F_2
  \right\}
  \\[1ex]
  &=
  \left\{
  \begin{pmatrix}
    0 & 0 & 0\\
    0 & 0 & 0\\
    0 & 0 & 0
  \end{pmatrix},
  \begin{pmatrix}
    1 & 0 & 0\\
    0 & 1 & 0\\
    0 & 0 & 1
  \end{pmatrix},
  \begin{pmatrix}
    0 & 0 & 0\\
    1 & 1 & 0\\
    0 & 0 & 0
  \end{pmatrix},
  \begin{pmatrix}
    1 & 0 & 0\\
    1 & 0 & 0\\
    0 & 0 & 1
  \end{pmatrix}
  \right\}.
\end{align*}

\subsection{A generator basis from primitive idempotents}
\label{subsec:generator-basis}

A matrix $\mathbf e \in \mathcal T$ is an \emph{idempotent} if $\mathbf e^2 = \mathbf e$.
A nonzero idempotent is \emph{primitive} if it is not a sum of two nonzero orthogonal idempotents in the same algebra.
Choose a complete family of primitive orthogonal idempotents $\mathbf e_1, \ldots, \mathbf e_s \in \mathcal T$, so that
\begin{equation}
\label{eq:generator-primitive-family}
  \mathbf e_i^2 = \mathbf e_i \ne 0,
  \qquad
  \mathbf e_i \mathbf e_j = 0 \quad(i \ne j),
  \qquad \sum_{i=1}^s \mathbf e_i = \mathbf I_m \quad \text{($m \times m$ identity matrix)}.
\end{equation}
Over a fixed finite field, this family can be computed deterministically in polynomial time from the structure constants of $\mathcal T$~\cite[Proposition~11]{ChistovIvanyosKarpinski1997}.

Consider $\pi: \mathcal E \twoheadrightarrow \mathcal T$.
By Lemma~\ref{lem:generator-top-nilpotent}, $\mathcal I = \Ker \pi$ is nilpotent, and $\mathcal T \cong \mathcal E / \mathcal I$.
It follows from the idempotent-lifting theorem \cite[Theorem~6.18]{Linckelmann2014} that a complete primitive orthogonal family $\mathbf E_1, \ldots, \mathbf E_s \in \mathcal E$ exists satisfying $\pi(\mathbf E_i) = \mathbf e_i$.
Writing $\mathbf e_{i,\mathbf g}$ for the diagonal block of $\mathbf e_i$ corresponding to row grade $\mathbf g$, we have $(\mathbf E_i)_{\mathbf g\mathbf g}=\mathbf e_{i,\mathbf g}$: lifting preserves all diagonal blocks.

Next, consider $\theta: \mathcal E \twoheadrightarrow \operatorname{End}_{R,0}(M)$.
By Lemma~\ref{lem:generator-top-nilpotent}, $\mathcal K = \Ker \theta \subseteq \mathcal I$ and is thus nilpotent.
Under a quotient by a nilpotent ideal, nonzero idempotents remain nonzero and primitivity is preserved.
Consequently, the maps $\bar E_i = \theta(\mathbf E_i)$ form a complete primitive orthogonal family in $\operatorname{End}_{R,0}(M)$.
Their images give the indecomposable decomposition $M = \bigoplus_{i=1}^s \im \bar E_i$.
Note that the algorithm computes only the $\mathbf e_i$; the lifts $\mathbf E_i$ are used only in the proof.

The equations in \eqref{eq:generator-primitive-family} imply
\[
  \field^{m_{\mathbf g}} = \bigoplus_{i=1}^s \im \mathbf e_{i,\mathbf g}.
\]
Choose bases of these images and concatenate them, omitting zero images, to form
\begin{equation}
\label{eq:generator-image-bases}
  \mathbf Q_{\mathbf g} = \big[\basis(\im \mathbf e_{1,\mathbf g}) \mid \cdots \mid \basis(\im \mathbf e_{s,\mathbf g})\big] \in \Mat_{m_{\mathbf g} \times m_{\mathbf g}}(\field),
  \qquad
  \mathbf Q = \diag_{\mathbf g \in \Gamma} \mathbf Q_{\mathbf g}.
\end{equation}
Each $\mathbf Q_{\mathbf g}$ is invertible, and $\mathbf Q$ is a block diagonal change of generator basis.
Set
\begin{equation}
\label{eq:generator-coordinate-change}
  \mathbf P_0 = \mathbf Q^{-1} \mathbf P.
\end{equation}
For every $i$ and $\mathbf g$, the matrix $\mathbf Q_{\mathbf g}^{-1} \mathbf e_{i,\mathbf g}\mathbf Q_{\mathbf g}$ is diagonal with entries in $\{0,1\}$.
Consequently, the equal-grade blocks of $\widehat{\mathbf E}_i = \mathbf Q^{-1} \mathbf E_i \mathbf Q$ are diagonal.
This property allows us to separate equal row grades while keeping the matrices $\widehat{\mathbf E}_i$ admissible, which we show next.

\paragraph*{Running example continued.}
The last two elements of $\mathcal T$ computed above form a complete primitive orthogonal family:
\[
  \mathbf e_1=
  \begin{pmatrix}
    1 & 0 & 0\\
    1 & 0 & 0\\
    0 & 0 & 1
  \end{pmatrix},
  \qquad
  \mathbf e_2=
  \begin{pmatrix}
    0 & 0 & 0\\
    1 & 1 & 0\\
    0 & 0 & 0
  \end{pmatrix}.
\]
Indeed, $\mathbf e_1 + \mathbf e_2 = \mathbf I_3$ and $\mathbf e_1 \mathbf e_2 = \mathbf e_2 \mathbf e_1 = 0$, and they are primitive as the only other elements in $\mathcal T$ are $\mathbf 0$ and $\mathbf I_3$.

To form $\mathbf Q_{(0,1)}$, note that $\im\mathbf e_{1,(0,1)}$ is spanned by $(1,1)^{\mathsf T}$ and $\im\mathbf e_{2,(0,1)}$ is spanned by $(0,1)^{\mathsf T}$.
To form $\mathbf Q_{(1,1)}$, note that $\im\mathbf e_{1,(1,1)}$ is spanned by $(1)$ and $\im\mathbf e_{2,(1,1)}$ is trivial.
Then,
\[
  \mathbf Q
  =\diag(\mathbf Q_{(0,1)},\mathbf Q_{(1,1)})
  =
  \begin{pmatrix}
    1 & 0 & 0\\
    1 & 1 & 0\\
    0 & 0 & 1
  \end{pmatrix}
  =\mathbf Q^{-1}.
\]
Thus $\mathbf C_0=\mathbf Q^{-1}\mathbf C$ is obtained by the row addition $r_2\gets r_2+r_1$.

\begin{figure}[htbp]
  \centering
  \setlength{\arraycolsep}{3.5pt}
  $
  \begin{array}{|l|cccc|}
    \hline
    \mathbf C_0 & (1,3) & (2,2) & (2,2) & (3,1) \\
    \hline
    (0,1) & 0 & 1 & 0 & 1 \\
    (0,1) & 0 & 1 & 1 & 0 \\
    (1,1) & 1 & 1 & 0 & 1 \\
    \hline
  \end{array}
  $
  \caption{The matrix after the generator basis change, before grade refinement.}
\label{fig:running-example-generator-basis}
\end{figure}

\subsection{Grade refinement and preservation of total diagonalizations}
\label{subsec:generator-grading}

We now refine the grades of $\mathbf P_0$ so that its rows become distinctly graded, without changing its entries.
Let $L = m + 1$ and $\mathbf 1 = (1, \ldots, 1) \in \mathbb Z^d$.
Assign row $i$ and column $j$ the grades
\begin{equation}
\label{eq:generator-refined-grade}
  \widetilde{\mathbf g}_i = L\mathbf g_i + i\mathbf 1,
  \qquad
  \widetilde{\mathbf h}_j = L\mathbf h_j + m\mathbf 1.
\end{equation}
Let $\widetilde{\mathbf P}$ have the entries of $\mathbf P_0$ and these refined grades.
The restoration map is $\rho(\mathbf u) = \lfloor \mathbf u / L \rfloor$, with the floor taken coordinatewise.

Scaling by $L$ preserves every strict coordinate inequality, since the added integers differ by less than $L$.
Our row ordering gives $i<i'$ whenever $\mathbf g_i<\mathbf g_{i'}$, so comparisons between distinct original row grades are preserved.
All column-grade comparisons are preserved because their offsets coincide, and all row-to-column comparisons are preserved because $i\leq m$.
Equal-grade rows become a chain in row order, making all row grades distinct.

The matrix $\widetilde{\mathbf P}$ remains minimal.
Every nonzero entry still has row grade strictly smaller than its column grade, so $\widetilde{\mathbf P}$ is graded and row-minimal.
Column-grade comparisons are unchanged, so a column change creating a zero column in $\widetilde{\mathbf P}$ would also create one in $\mathbf P_0$, contradicting semi column-minimality.

Restoration applies $\rho$ to every row and column grade, including the grades of free blocks, without changing the matrix coefficients.
Algorithm~\ref{alg:generator-distinctification} summarizes the construction.
The construction above establishes claims 1 and 2 of Theorem~\ref{thm:distinct-row-grades}.
We prove claim 3 below and analyze the computational complexity in Section~\ref{subsec:GD-complexity}.

\begin{algorithm}[htbp]
  \caption{Generator distinctification (GD)}
  \label{alg:generator-distinctification}
  \Input{A minimal graded matrix $\mathbf P$}
  \Output{A minimal graded matrix $\widetilde{\mathbf P}$ with distinct row grades and a grade restoration map $\rho$}

  \If{$\mathbf P$ has distinct row grades}{
    \KwRet{$(\mathbf P, \mathrm{id})$}\;
  }

  Solve \eqref{eq:generator-compatible} for a basis of compatible pairs $(\mathbf U,\mathbf V)$\;
  Retain the $\mathbf U$ components and remove linear dependencies to obtain a basis of $\mathcal E$\;
  Apply $\pi$ to this basis and remove linear dependencies to obtain a basis of $\mathcal T$\;
  Compute a complete primitive orthogonal family $\mathbf e_1,\ldots,\mathbf e_s\in\mathcal T$ using~\cite[Proposition~11]{ChistovIvanyosKarpinski1997}\;

  \For{each row grade $\mathbf g\in\Gamma$}{
    $\mathbf Q_{\mathbf g} \gets
      [\basis(\im \mathbf e_{1,\mathbf g}) \mid \cdots
      \mid \basis(\im \mathbf e_{s,\mathbf g})]$,
      omitting zero images\;
  }

  $\mathbf Q \gets \diag_{\mathbf g\in\Gamma}\mathbf Q_{\mathbf g}$\;
  $\mathbf P_0 \gets \mathbf Q^{-1}\mathbf P$\;
  Refine the grades of $\mathbf P_0$ as in Section~\ref{subsec:generator-grading}, obtaining $\widetilde{\mathbf P}$ and $\rho$\;
  \KwRet{$(\widetilde{\mathbf P},\rho)$}\;
\end{algorithm}

\begin{proof}[Proof of claim 3 in Theorem~\ref{thm:distinct-row-grades}]
  Section~\ref{subsec:generator-basis} provides a complete primitive orthogonal family $\mathbf E_1, \ldots, \mathbf E_s \in \mathcal E$ whose induced maps split $M$ into $s$ indecomposable summands.
  For each $i$, choose an admissible matrix $\mathbf V_i$ satisfying $\mathbf E_i \mathbf P = \mathbf P \mathbf V_i$.
  After the generator basis change, the matrix $\widehat{\mathbf E}_i = \mathbf Q^{-1} \mathbf E_i \mathbf Q$ satisfies $\widehat{\mathbf E}_i \mathbf P_0 = (\mathbf Q^{-1} \mathbf E_i \mathbf Q) (\mathbf Q^{-1} \mathbf P) = \mathbf Q^{-1} \mathbf E_i \mathbf P = \mathbf Q^{-1} \mathbf P \mathbf V_i = \mathbf P_0 \mathbf V_i$.

  Regrade the rows and columns of $\widehat{\mathbf E}_i$ by the refined generator grades, and those of $\mathbf V_i$ by the refined relation grades, retaining the same notation for these matrices.
  We first show that each $\widehat{\mathbf E}_i$ remains compatible after refinement.
  Its entries between distinct rows of the same original grade are zero, by the construction of $\mathbf Q$.
  Its diagonal entries remain admissible, as do its entries between different original row grades, since comparisons between these grades are preserved.
  The relation matrix $\mathbf V_i$ also remains admissible because column-grade comparisons are unchanged.
  Since $\widehat{\mathbf E}_i \mathbf P_0 = \mathbf P_0 \mathbf V_i$ before the refinement, and refinement does not change coefficients, $\widehat{\mathbf E}_i \widetilde{\mathbf P} = \widetilde{\mathbf P} \mathbf V_i$.

  Thus the matrices $\widehat{\mathbf E}_1, \ldots, \widehat{\mathbf E}_s$ form a complete orthogonal idempotent family in the compatible-generator algebra $\widetilde{\mathcal E}$ of $\widetilde{\mathbf P}$.
  Every generator or relation matrix admissible after refinement is admissible after restoration.
  Consequently, $\widetilde{\mathcal E} \subseteq \mathbf Q^{-1} \mathcal E \mathbf Q$.
  Each $\widehat{\mathbf E}_i$ is primitive in the larger algebra and hence in the smaller one.
  By Lemma~\ref{lem:generator-top-nilpotent}, applied to the minimal matrix $\widetilde{\mathbf P}$, the induced maps on $\widetilde M=\cok\widetilde{\mathbf P}$ are nonzero and primitive.
  Their images therefore give a decomposition of $\widetilde M$ into $s$ indecomposable summands.

  Now take any total diagonalization of $\widetilde{\mathbf P}$.
  By the decomposition correspondence and the Krull--Schmidt theorem, it has exactly $s$ blocks.
  Restore the original grades on these blocks and on the changes of basis producing them.
  Every change of basis remains admissible, and all coefficient identities and invertibility are preserved.
  The result is a diagonalization of $\mathbf P_0 \simeq \mathbf P$ into $s$ nonempty minimal blocks.
  Each has nonzero cokernel, since the minimal presentation of the zero module is empty.
  Since $M$ has exactly $s$ indecomposable summands, none of these blocks can split further.
  The restored diagonalization is therefore total.
\end{proof}

\begin{figure}[htbp]
  \centering
  \begingroup
  \definecolor{genone}{HTML}{007F83}
  \definecolor{gentwo}{HTML}{DB6B16}
  \definecolor{genthree}{HTML}{8D4BA8}
  \definecolor{relone}{HTML}{2563B5}
  \definecolor{reltwo}{HTML}{C63753}
  \definecolor{relthree}{HTML}{B18A00}
  \definecolor{relfour}{HTML}{41834B}

  \newcommand{\gradecross}[4]{%
    \begin{scope}[shift={(#1,#2)}]
      \draw[white,line width=3pt]
        (-2.8pt,-2.8pt)--(2.8pt,2.8pt)
        (-2.8pt,2.8pt)--(2.8pt,-2.8pt);
      \draw[#3,line width=1.5pt]
        (-2.8pt,-2.8pt)--(0,0)--(-2.8pt,2.8pt);
      \draw[#4,line width=1.5pt]
        (2.8pt,-2.8pt)--(0,0)--(2.8pt,2.8pt);
    \end{scope}%
  }
  \newcommand{\gradecircle}[4]{%
    \begin{scope}[shift={(#1,#2)}]
      \fill[#3]
        (0,3.3pt)
        arc[start angle=90,end angle=270,radius=3.3pt]
        -- cycle;
      \fill[#4]
        (0,-3.3pt)
        arc[start angle=-90,end angle=90,radius=3.3pt]
        -- cycle;
    \end{scope}%
  }

  \begin{tikzpicture}[font=\small,>=Stealth]
    \begin{scope}[x=1.35cm,y=1.35cm]
      \draw[gray!20,step=1.35cm] (0,0) grid (3,3);
      \draw[->] (0,0)--(3.5,0) node[right] {$x_1$};
      \draw[->] (0,0)--(0,3.5) node[above] {$x_2$};
      \node[below left] at (0,0) {$0$};

      \foreach \t in {1,2,3}{
        \draw (\t,0)--++(0,-2pt) node[below] {$\t$};
        \draw (0,\t)--++(-2pt,0) node[left] {$\t$};
      }
      \node at (1.5,3.95) {Original grades};

      \gradecross{0}{1}{genone}{gentwo}
      \node[above right] at (0,1) {$r_1,r_2$};
      \gradecross{1}{1}{genthree}{genthree}
      \node[below right] at (1,1) {$r_3$};

      \gradecircle{1}{3}{relone}{relone}
      \node[above right] at (1,3) {$c_1$};
      \gradecircle{2}{2}{reltwo}{relthree}
      \node[above right] at (2,2) {$c_2,c_3$};
      \gradecircle{3}{1}{relfour}{relfour}
      \node[above right] at (3,1) {$c_4$};
    \end{scope}

    \draw[->,thick]
      (5.1cm,2.3cm)--(6.1cm,2.3cm);

    \draw[->,thick]
      (6.1cm,1.9cm)--(5.1cm,1.9cm)
      node[midway,below] {$\rho$};

    \begin{scope}[shift={(7cm,0)},x=.27cm,y=.27cm]
      \draw[gray!20,step=1.35cm] (0,0) grid (15,15);
      \draw[->] (0,0)--(17.5,0) node[right] {$x_1$};
      \draw[->] (0,0)--(0,17.5) node[above] {$x_2$};
      \node[below left] at (0,0) {$0$};

      \foreach \t in {5,10,15}{
        \draw (\t,0)--++(0,-2pt) node[below] {$\t$};
        \draw (0,\t)--++(-2pt,0) node[left] {$\t$};
      }
      \node at (7.5,19.75) {Refined grades};

      \gradecross{1}{5}{genone}{genone}
      \node[below right,inner sep=2pt] at (1,5) {$r_1$};
      \gradecross{2}{6}{gentwo}{gentwo}
      \node[above right,inner sep=2pt] at (2,6) {$r_2$};
      \gradecross{7}{7}{genthree}{genthree}
      \node[below right] at (7,7) {$r_3$};

      \gradecircle{7}{15}{relone}{relone}
      \node[above right] at (7,15) {$c_1$};
      \gradecircle{11}{11}{reltwo}{relthree}
      \node[above right] at (11,11) {$c_2,c_3$};
      \gradecircle{15}{7}{relfour}{relfour}
      \node[above right] at (15,7) {$c_4$};
    \end{scope}
  \end{tikzpicture}
  \endgroup
  \caption{Grade refinement with $L=4$ for $\mathbf C_0$ in the running example.
    Crosses indicate generator grades and circles indicate relation grades, with colors preserved under refinement.
    Two-color markers represent coincident grades.
    The generator grades become distinct, while repeated relation grades remain equal.
    The two plots use different scales.
  }
\label{fig:grade-refinement}
\end{figure}
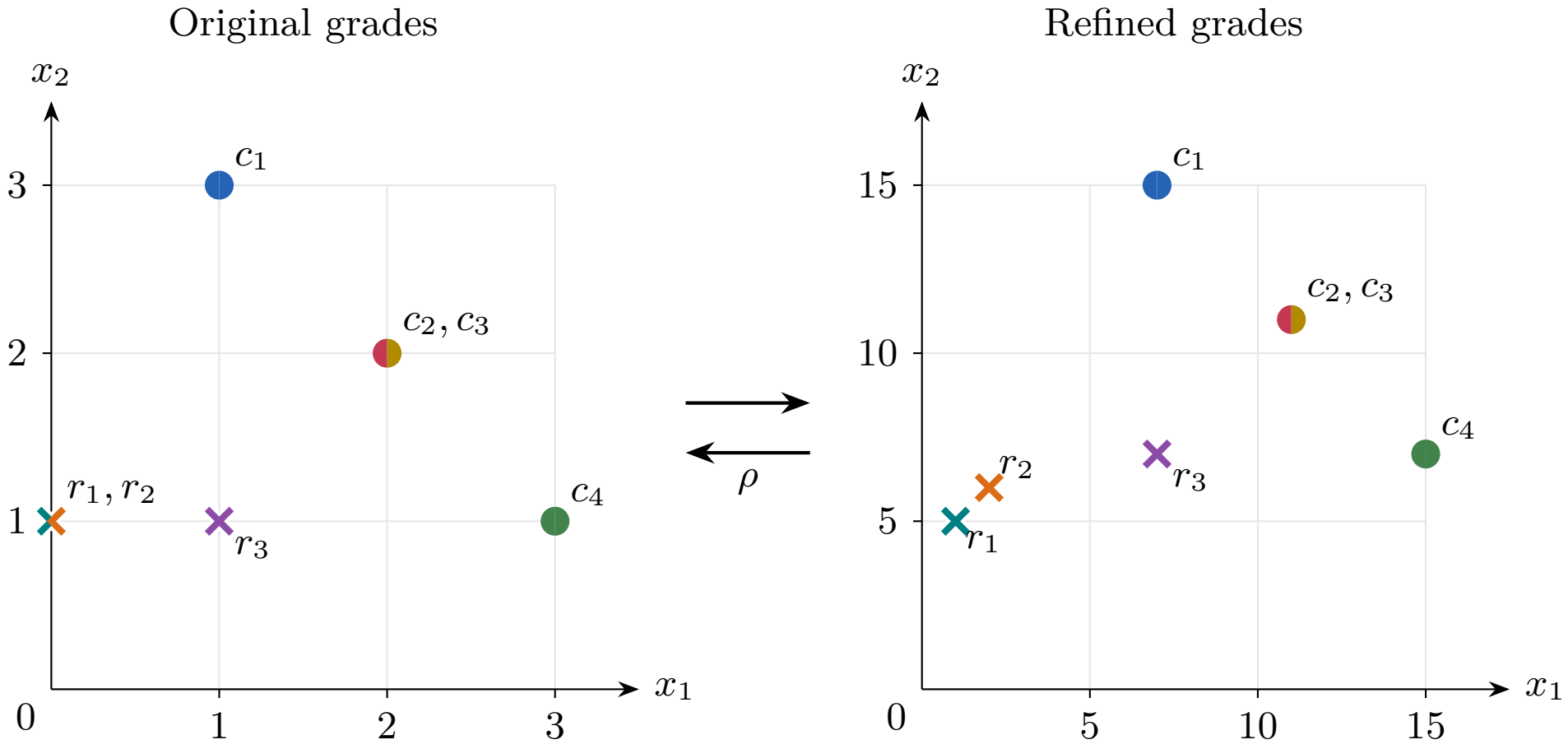

\paragraph*{Running example continued.}
For $\mathbf C_0$, we have $m=3$ and hence $L=4$.
The resulting matrix $\widetilde{\mathbf C}$ has the coefficients of $\mathbf C_0$, row grades $(1,5),(2,6),(7,7)$, and column grades $(7,15),(11,11),(11,11),(15,7)$.
Figure~\ref{fig:grade-refinement} shows this refinement and the restoration map.

\subsection{Computational complexity}
\label{subsec:GD-complexity}

The empty input is handled separately, so assume $m > 0$.
Let $N = m + n$, let $t = \max_{\mathbf g\in \Gamma} m_{\mathbf g}$ be the maximum row-grade multiplicity, and let $b = \dim_{\field} \mathcal T \leq \sum_{\mathbf g \in \Gamma} m_{\mathbf g}^2 \leq mt$.
Throughout this complexity analysis, the number of parameters $d$ is fixed, and field operations and arithmetic and comparisons on grade coordinates have unit cost.
This convention is consistent with the complexity bounds of Dey, Jendrysiak, and Kerber~\cite[Proposition~14 and Theorem~18]{DJK25}, which likewise do not explicitly track dependence on $d$.
Space is measured by the number of stored field elements, coordinate values, and indices, including the input and output.

Let $T_{\mathrm{prim}}(b)$ and $S_{\mathrm{prim}}(b)$ be nondecreasing worst-case time and space bounds for the primitive-idempotent subroutine on algebras of dimension at most $b$, supplied by structure constants over the fixed field.
Proposition~11 of~\cite{ChistovIvanyosKarpinski1997} gives a deterministic polynomial bound for $T_{\mathrm{prim}}(b)$ in this setting; polynomial space follows as well.
We retain these costs explicitly because the cited proposition does not specify a numerical exponent.

\begin{theorem}[Time and space]
\label{thm:generator-complexity}
The construction of Theorem~\ref{thm:distinct-row-grades} can be implemented in
  \begin{displaymath}
    O\!\left(N^6+b^2mt^2+b^4+T_{\mathrm{prim}}(b)\right)
    \quad\text{and}\quad
    O\!\left(N^4+b^3+S_{\mathrm{prim}}(b)\right)
  \end{displaymath}
  time and space, respectively.
  In particular, since $b\leq m^2$ and $t\leq m$, the bounds are
  \begin{displaymath}
    O\!\left(N^8+T_{\mathrm{prim}}(N^2)\right)
    \quad\text{and}\quad
    O\!\left(N^6+S_{\mathrm{prim}}(N^2)\right)
  \end{displaymath}
  respectively, and both are polynomial over a fixed finite field.
\end{theorem}

\begin{proof}
  Let $D = m^2 + n^2 \leq N^2$ and $\eta = \sum_{\mathbf g \in \Gamma} m_{\mathbf g}^2 \leq m^2$.
  The linear system in~\eqref{eq:generator-compatible} has at most $mn$ equations and $D$ unknowns, so Gaussian elimination computes a basis of its kernel in $O(D^3) \subseteq O(N^6)$ field operations and $O(D^2)\subseteq O(N^4)$ space.
  Projecting this basis to the generator coordinates and then to equal-grade blocks, with elimination of linear dependencies at each stage, satisfies the same bounds.

  The primitive-idempotent routine of~\cite[Proposition~11]{ChistovIvanyosKarpinski1997} takes the algebra through its structure constants, so we first express every product of basis matrices as a linear combination of the basis.
  Let $\mathbf B_1, \ldots, \mathbf B_b$ be the computed basis of $\mathcal T$.
  To express each product $\mathbf B_i \mathbf B_j$ as a linear combination of basis vectors, we flatten these matrices to vector form and reduce the products against the resulting matrix of vectors.
  In particular, let $\mathbf C \in \Mat_{\eta \times b}(\field)$ be the matrix whose column $i$ contains the flattened equal-grade blocks of $\mathbf B_i$, in a fixed order.
  Rather than solving a separate linear system for each product, we select $b$ independent rows to get an invertible submatrix $\mathbf C_* \in \Mat_{b \times b} (\field)$, and compute the inverse $\mathbf C_*^{-1}$ once.
  This takes $O(\eta b^2 + b^3)$ operations and $O(\eta b + b^2)$ space, already covered by the preceding bounds.
  Then, for each ordered pair $(i,j)$, compute the product $\mathbf B_i \mathbf B_j$, flatten its equal-grade blocks, retain the entries in the selected $b$ rows, and multiply the resulting vector by $\mathbf C_*^{-1}$.
  The product takes $O\!\left(\sum_{\mathbf g\in\Gamma}m_{\mathbf g}^3\right)\subseteq O(mt^2)$ operations, and computing these coefficients takes $O(b^2)$.
  Thus all structure constants, defined by
  \begin{displaymath}
    \mathbf B_i \mathbf B_j = \sum_{\ell=1}^{b} \mu_{ij \ell} \mathbf B_\ell,
  \end{displaymath}
  are computed in $O(b^2mt^2+b^4)$ operations.
  Process one product at a time and retain only its $b$ coordinates, so the table stores $b^3$ field elements rather than all products as matrices.
  The subsequent primitive-idempotent call contributes $T_{\mathrm{prim}}(b)$ time and $S_{\mathrm{prim}}(b)$ space.

  There are at most $m$ nonzero orthogonal idempotents in the output family, since their images form a direct sum in $\field^m$.
  The routine returns each idempotent through its coefficients in the basis $\mathbf B_1,\ldots,\mathbf B_b$.
  To recover the matrices, we therefore compute
  \[
    \mathbf e_i=\sum_{\ell=1}^{b}a_{i\ell}\mathbf B_\ell.
  \]
  Each sum costs $O(b\eta)$ operations, giving $O(mb\eta)$ operations for the entire family.
  We then compute a basis of the image of each equal-grade block $\mathbf e_{i,\mathbf g}$ and concatenate these bases to form $\mathbf Q_{\mathbf g}$ as in~\eqref{eq:generator-image-bases}.
  Gaussian elimination on each $m_{\mathbf g}\times m_{\mathbf g}$ block costs $O(m_{\mathbf g}^3)$ operations, giving $O(m\sum_{\mathbf g}m_{\mathbf g}^3)$ operations overall.
  Finally, inverting the blocks of $\mathbf Q$ costs $O(\sum_{\mathbf g}m_{\mathbf g}^3)$ operations, and forming $\mathbf Q^{-1}\mathbf P$ in~\eqref{eq:generator-coordinate-change} costs $O(n\eta)$ operations.
  These costs are all covered by $O(N^6)$ time and $O(N^4)$ space.

  The rows are already ordered as required.
  Assigning the refined grades takes $O(N)$ time and $O(N)$ space.
  The restoration map is given by coordinatewise floor division by $L=m+1$.
  Combining these bounds proves the theorem.
\end{proof}

These bounds concern Algorithm~\ref{alg:generator-distinctification}; the implementation optimizations are described in Appendix~\ref{app:implementation-of-gd-adjkf}.

\section{Algorithms}

We use DJKF followed by ADJKF to obtain the initial diagonalization, which we call \emph{preprocessing}.
Some resulting blocks can be recognized immediately as indecomposable, such as blocks with a single row.
We call the identification and removal of such blocks from further computation \emph{distillation}.
We totally diagonalize the remaining blocks using GD-ADJKF or DJK and combine the results with the blocks identified by distillation.


\subsection{GD-ADJKF: Generator distinctification followed by ADJKF}

Algorithm~\ref{alg:GD-ADJKF} (GD-ADJKF) reduces total diagonalization to the case of distinct row grades, where ADJKF is guaranteed to return a total diagonalization.
Given a minimal graded matrix $\mathbf P$, generator distinctification produces a minimal graded matrix $\widetilde{\mathbf P}$ with this property.
We apply ADJKF to $\widetilde{\mathbf P}$ and restore the original grades in the resulting blocks.
By the correspondence established in Section~\ref{sec:distinct-row-grades}, these blocks form a total diagonalization of $\mathbf P$.

\begin{algorithm}[htbp]
  \caption{GD-ADJKF}
  \label{alg:GD-ADJKF}
  \Input{A minimal graded matrix $\mathbf P$}
  \Output{A total diagonalization of $\mathbf P$}

  $(\widetilde{\mathbf P},\rho) \gets
    \textsc{GD}(\mathbf P)$\;
  $\mathcal D \gets \textsc{ADJKF}(\widetilde{\mathbf P})$\;
  Apply $\rho$ to every row and column grade of every block in $\mathcal D$\;
  \KwRet{$\mathcal D$}\;
\end{algorithm}

\begin{theorem}
\label{thm:GD-ADJKF}
  Over a fixed finite field, GD-ADJKF computes a total diagonalization of a minimal graded matrix $\mathbf P$ in $O(N^8+T_{\mathrm{prim}}(N^2))$ time, where $T_{\mathrm{prim}}(b)$ is the polynomial bound for primitive-idempotent computation specified in Section~\ref{subsec:GD-complexity}.
\end{theorem}

\begin{proof}
  Theorem~\ref{thm:ADJKF} guarantees that ADJKF returns a total diagonalization of the matrix produced by GD.
  By claim~3 of Theorem~\ref{thm:distinct-row-grades}, restoring its grades gives a total diagonalization of $\mathbf P$.
  Since GD preserves matrix dimensions, the runtime follows from Theorems~\ref{thm:generator-complexity} and~\ref{thm:ADJKF}, with the $O(N^{2\omega+1})$ cost of ADJKF absorbed by $O(N^8)$.
\end{proof}

\subsection{Preprocessing and distillation}

We first apply DJKF to $\mathbf P$ and then apply ADJKF independently to each block not removed by distillation.
This preprocessing produces a diagonalization of $\mathbf P$, which need not be total.

\begin{algorithm}[htbp]
  \caption{Preprocessing}
  \label{alg:preprocessing}
  \Input{A minimal graded matrix $\mathbf P$}
  \Output{Sets $\mathcal I$ of certified indecomposable blocks and $\mathcal R$ of remaining blocks}

  $\mathcal I,\mathcal R \gets \emptyset,\emptyset$\;
  \For{block $\mathbf B\in\textsc{DJKF}(\mathbf P)$}{
    \If{$\mathbf B$ has distinct column grades \textbf{or} one row}{
      $\mathcal I \gets \mathcal I\sqcup\{\mathbf B\}$ \Comment*[r]{Distillation}
      \Continue\;
    }
    \For{block $\mathbf C\in\textsc{ADJKF}(\mathbf B)$}{
      \eIf{$\mathbf C$ has distinct row grades}{
        $\mathcal I \gets \mathcal I\sqcup\{\mathbf C\}$ \Comment*[r]{Distillation}
      }{
        $\mathcal R \gets \mathcal R\sqcup\{\mathbf C\}$\;
      }
    }
  }
  \KwRet{$(\mathcal I,\mathcal R)$}\;
\end{algorithm}

The following theorem justifies the \emph{distillation} conditions in Algorithm~\ref{alg:preprocessing}.

\begin{theorem}
\label{thm:distill}
  Let $\mathbf P$ be a minimal graded matrix and $\diag(\mathbf P_1, \ldots, \mathbf P_s)$ be the diagonalization returned by DJKF.
  Then, $\mathbf P_i$ is indecomposable if its columns are distinctly graded or it has one row.
  Moreover, each $\mathbf P_i$ is either a free block or has a minimal anti-transpose.
\end{theorem}

\begin{proof}
  First, we inductively show that every current block with distinct column grades is indecomposable.
  Initially, the blocks are single rows without columns, satisfying the base case.

  Suppose that a column $\mathbf c$ of grade $\alpha$ merges blocks $\mathbf B_1, \ldots, \mathbf B_s$ into a block $\mathbf B$ with distinct column grades.
  Each $\mathbf B_j$ also has distinct column grades, so is indecomposable by induction.
  Let $\mathbf Q = [\diag(\mathbf B_1, \ldots, \mathbf B_s) \mid \mathbf c_B]$, where $\mathbf c_B$ is the reduced column restricted to their rows.
  The processed prefix is minimal: row-minimality is inherited, and a column change producing a zero column in the prefix would extend to one in the full matrix.
  Hence its block $\mathbf Q$ is minimal.
  The blocks $\mathbf B_1, \ldots, \mathbf B_s$ are indecomposable, and the processing order ensures that no column of these blocks has grade strictly greater than $\alpha$.
  Thus $\mathbf Q$ is $\alpha$-decomposed in the sense of~\cite[Definition~11]{DJK25}.

  If $\mathbf Q$ were decomposable, the single-column case of~\cite[Lemma~13]{DJK25} would give a \textsc{BlockReduce} solution clearing the new column on some $\mathbf B_j$.
  Writing $\mathbf c_\ell$ for the restriction of $\mathbf c_B$ to the rows of $\mathbf B_\ell$, this solution consists of admissible matrices $\mathbf A_\ell, \mathbf D_\ell$ and a column $\mathbf z$ satisfying
  \[
  \begin{aligned}
    \mathbf A_\ell \mathbf B_\ell + \mathbf B_j \mathbf D_\ell &= 0 && (\ell \ne j),\\
    \mathbf c_j + \sum_{\ell \ne j} \mathbf A_\ell \mathbf c_\ell + \mathbf B_j \mathbf z &= 0.
  \end{aligned}
  \]
  Extend the solution to the full matrix by setting $\mathbf A_\ell = \mathbf D_\ell = 0$ for every block outside $\mathbf B_1, \ldots, \mathbf B_s$.
  Each additional equation is then $0 = 0$, and the equation clearing $\mathbf c_j$ is unchanged.
  Moreover, the matrices $\mathbf B_\ell$ and columns $\mathbf c_\ell$ used here remain unchanged throughout the iteration, since calls targeting these blocks fail and successful calls preserve these entries.
  The extended solution shows that the \textsc{BlockReduce} call targeting $\mathbf B_j$ should have succeeded, so $\mathbf B_j$ would not have been included in the merge, a contradiction.
  Thus $\mathbf B$ is indecomposable.
  All other blocks remain unchanged, completing the induction.

  If a returned block has one row, it is indecomposable: every nonempty block of a minimal matrix has at least one row, so it cannot split into two nonempty blocks.

  Second, we prove inductively that every current block containing a column has a semi column-minimal anti-transpose.
  Equivalently, no row of such a block is a linear combination of other rows whose grades are greater than or equal to its grade.
  Initially, all blocks are free, so the assertion holds.

  Suppose that a newly merged block $\mathbf B$ has a dependence $r = \sum_{r^\prime \ne r} a_{r^\prime} r^\prime$, where $a_{r^\prime} \ne 0$ only if $\gr(r) \leq \gr(r^\prime)$.
  Let $\mathbf D$ be the old block containing $r$.
  Restricting this equality to the columns of $\mathbf D$ gives a row dependence within $\mathbf D$, since rows of other old blocks vanish on these columns.
  Since $\mathbf D$ does not have a semi column-minimal anti-transpose, the inductive hypothesis implies that $\mathbf D$ is a free block.

  The admissible row additions $r \gets r - \sum_{r^\prime \ne r} a_{r^\prime} r^\prime$ clear the new column on $\mathbf D$ while preserving all old columns.
  With all column-operation variables set to zero, they therefore solve the \textsc{BlockReduce} system targeting $\mathbf D$.
  As above, the old blocks and new-column entries participating in the merge were unchanged when $\mathbf D$ was tested, and the solution extends by zero to all other blocks.
  Thus the call targeting $\mathbf D$ should have succeeded, contradicting its inclusion in the merge.
  Blocks outside the merge retain the inductive property because their old columns remain unchanged.

  Hence every nonfree output block has a semi column-minimal anti-transpose.
  Its anti-transpose is also row-minimal, since the block is minimal and anti-transposition preserves row-minimality.

  The argument also applies when using the column reductions of~\cite[Section~4]{DJK25}, as in our implementation.
  These replace $\mathbf c_\ell$ by $\mathbf c'_\ell = \mathbf c_\ell + \mathbf B_\ell \mathbf w_\ell$ for admissible coefficient columns $\mathbf w_\ell$, without changing the old blocks.
  If the reduced columns admit a clearing solution $(\mathbf A_\ell, \mathbf D_\ell, \mathbf z')$, then $\mathbf A_\ell \mathbf B_\ell = -\mathbf B_j \mathbf D_\ell$ shows that the original columns admit the same solution with $\mathbf z = \mathbf z' + \mathbf w_j - \sum_{\ell\ne j} \mathbf D_\ell \mathbf w_\ell$.
  This column remains admissible.
  Thus these reductions cannot create a clearing solution that was unavailable when a block was tested.
  They also preserve admissible row dependencies, being invertible column operations, so the free-block argument applies as well.
\end{proof}

For ADJKF, the condition becomes distinct row grades, by Theorem~\ref{thm:distill} and Lemma~\ref{lemma:corresponding-total-diag}.
By Theorem~\ref{thm:distill}, setting aside free blocks after DJKF suffices to omit ADJKF's minimization step, even without the other distillation checks.
The same holds for a subsequent GD-ADJKF call, since any free summand after GD would restore to a free summand before GD.

\begin{remark}
  Preprocessing can be repeated on the remaining blocks and may split them further (Figure~\ref{fig:preprocessing-not-idempotent}).
\end{remark}

\begin{figure}[htbp]
  \centering
  \setlength{\arraycolsep}{3.5pt}
  \resizebox{\linewidth}{!}{$
    \begin{array}{|l|cccc|}
      \hline
      \mathbf P & (1,2) & (1,2) & (2,1) & (2,1) \\
      \hline
      (0,1) & \lbcell 1 & \lbcell 0 & \lbcell 1 & \lbcell 0 \\
      (1,0) & \lbcell 0 & \lbcell 0 & \lbcell 1 & \lbcell 1 \\
      (1,0) & \lbcell 1 & \lbcell 1 & \lbcell 1 & \lbcell 1 \\
      \hline
    \end{array}
    \;\xrightarrow{\mathrm{PP}}\;
    \begin{array}{|l|cccc|}
      \hline
      \mathbf P^{(1)} & (1,2) & (2,1) & (1,2) & (2,1) \\
      \hline
      (1,0) & \lbcell 1 & \lbcell 0 & 0 & 0 \\
      (1,0) & \lbcell 1 & \lbcell 1 & 0 & 0 \\
      (0,1) & 0 & 0 & \lrcell 1 & \lrcell 1 \\
      \hline
    \end{array}
    \;\xrightarrow{\mathrm{PP}}\;
    \begin{array}{|l|cccc|}
      \hline
      \mathbf P^{(2)} & (1,2) & (2,1) & (1,2) & (2,1) \\
      \hline
      (1,0) & \lbcell 1 & 0 & 0 & 0 \\
      (1,0) & 0 & \lpcell 1 & 0 & 0 \\
      (0,1) & 0 & 0 & \lrcell 1 & \lrcell 1 \\
      \hline
    \end{array}
  $}
  \caption{
    Preprocessing is not idempotent.
    Over $\mathbb F_2$, the first pass returns the red block as certified indecomposable and the blue block as remaining.
    A second pass splits the blue block.
    Certified blocks are carried forward unchanged; colors indicate blocks.
  }
\label{fig:preprocessing-not-idempotent}
\end{figure}

\paragraph*{Running example continued.}
The two indecomposable blocks set aside in Sections~\ref{subsec:DJKF} and~\ref{subsec:ADJKF} are precisely those removed by distillation.
We finish the example by applying ADJKF to the refined matrix $\widetilde{\mathbf C}$.
Since $\widetilde{\mathbf C}^{\vee}$ is already minimal, we directly apply DJKF.
After the first iteration, the blocks are $[\{1,3,4\},\{1\}]$ and $[\{2\},\emptyset]$.
In the second iteration, we visit the former first.
The addition $r_3\gets r_3+r_2$ clears its restriction of the second column, separating that column into the block $[\{2\},\{2\}]$.
The third column joins the other block without further operations.

\begin{figure}[htbp]
  \centering
  \resizebox{\linewidth}{!}{%
  \begin{tikzpicture}
    \def\rowstrut{\rule[-0.8ex]{0pt}{3ex}}
    \setlength{\arraycolsep}{3pt}
    \renewcommand{\arraystretch}{1}

    \node[inner sep=0pt, outer sep=0pt] (input) at (0,0) {$
      \begin{array}{|l|ccc|}
        \hline
        \rowstrut\widetilde{\mathbf C}^{\vee}
          & (-7,-7) & (-2,-6) & (-1,-5) \\
        \hline
        \rowstrut(-15,-7) & 1 & 0 & 1 \\
        \rowstrut(-11,-11) & 0 & 1 & 0 \\
        \rowstrut(-11,-11) & 1 & 1 & 1 \\
        \rowstrut(-7,-15) & 1 & 0 & 0 \\
        \hline
      \end{array}
    $};

    \coordinate (r2) at
      ($(input.north west)!0.5!(input.south west)+(-4pt,0)$);
    \coordinate (r3) at
      ($(input.north west)!0.7!(input.south west)+(-4pt,0)$);

    \draw[->, thick, black, dashed]
      (r2) .. controls +(-16pt,0) and +(-16pt,0) ..
      node[midway, fill=white, inner sep=1pt,
           font=\scriptsize] {1}
      (r3);

    \node[anchor=west, inner sep=0pt]
      (transition) at ($(input.east)+(8pt,0)$)
      {$\xrightarrow{\mathrm{DJKF}}$};

    \node[anchor=west, inner sep=0pt, outer sep=0pt]
      at ($(transition.east)+(8pt,0)$) {$
      \begin{array}{|l|ccc|}
        \hline
        \rowstrut\simeq\widetilde{\mathbf C}^{\vee}
          & (-2,-6) & (-7,-7) & (-1,-5) \\
        \hline
        \rowstrut(-11,-11)
          & \lpcell 1 & 0 & 0 \\
        \rowstrut(-15,-7)
          & 0 & \lbcell 1 & \lbcell 1 \\
        \rowstrut(-11,-11)
          & 0 & \lbcell 1 & \lbcell 1 \\
        \rowstrut(-7,-15)
          & 0 & \lbcell 1 & \lbcell 0 \\
        \hline
      \end{array}
    $};
  \end{tikzpicture}%
  }
  \caption{The final DJKF call.
    The numbered arrow indicates $r_3 \gets r_3 + r_2$, performed during the second iteration.
    The output rows and columns are reordered as $(2,1,3,4)$ and $(2,1,3)$, respectively, to group the resulting blocks.
  }
\label{fig:running-example-final-djkf}
\end{figure}

Anti-transposing the blocks and restoring their grades gives the total diagonalization of $\mathbf C$ below.

\begin{figure}[htbp]
  \centering
  \setlength{\arraycolsep}{3.5pt}
  $
  \begin{array}{|l|cccc|}
    \hline
    \simeq\mathbf C & (2,2) & (1,3) & (2,2) & (3,1) \\
    \hline
    (0,1) & \lpcell 1 & 0 & 0 & 0 \\
    (0,1) & 0 & \lbcell 0 & \lbcell 1 & \lbcell 1 \\
    (1,1) & 0 & \lbcell 1 & \lbcell 1 & \lbcell 1 \\
    \hline
  \end{array}
  $
  \caption{The two remaining indecomposable blocks after restoring the original grades.}
\label{fig:running-example-restored}
\end{figure}

Together with the two blocks removed by distillation, these give a total diagonalization of $\mathbf P$ into four indecomposable blocks.

\begin{figure}[htbp]
  \centering
  \setlength{\arraycolsep}{3.5pt}
  $
  \begin{array}{|l|cccccc|}
    \hline
    \simeq\mathbf P
      & (0,2) & (2,2) & (2,2) & (1,3) & (2,2) & (3,1) \\
    \hline
    (0,1)
      & \lrcell 1 & 0 & 0 & 0 & 0 & 0 \\
    (1,0)
      & 0 & \lpcell 1 & 0 & 0 & 0 & 0 \\
    (0,1)
      & 0 & 0 & \cellcolor{green!25}1 & 0 & 0 & 0 \\
    (0,1)
      & 0 & 0 & 0 & \lbcell 0 & \lbcell 1 & \lbcell 1 \\
    (1,1)
      & 0 & 0 & 0 & \lbcell 1 & \lbcell 1 & \lbcell 1 \\
    \hline
  \end{array}
  $
  \caption{The total diagonalization of $\mathbf P$.
    The red and purple blocks were removed by distillation; the green and blue blocks were obtained by GD-ADJKF.
    All grades have been restored.
  }
\label{fig:running-example-total-diagonalization}
\end{figure}

\section{Experiments}
\label{sec:experiments}

\subsection{Experimental setup}
\label{subsec:experimental-setup}

Over $\mathbb F_2$, we compare AIDA in exhaustive mode (DJK) and GD-ADJKF, each applied directly or after one preprocessing pass (Algorithm~\ref{alg:preprocessing}), with or without distillation.
Without distillation, free blocks are still set aside; all other blocks are placed in $\mathcal R$.
All GD-ADJKF configurations use O1 and O2 (Appendix~\ref{app:implementation-of-gd-adjkf}).
Every AIDA call uses hybrid search, retrieving candidates from precomputed search tables for dimensions at most $9$ and generating them during execution for larger dimensions.

We generate random bifiltered simplicial complexes on $v$ vertices.
Vertex grade coordinates are independent and uniform in $\{0,\ldots,g-1\}$.
We consider edges and then triangles, including each with probability $\rho$ if all its faces are present.
Each birth-grade coordinate is the maximum over its codimension-one faces plus an independent uniform value in $\{0,1\}$.
We compute a minimal presentation of $H_1$, without bounding $k$ or filtering by grade multiplicities.
Each setting in the tables has $100$ inputs, shared across all six configurations.

Experiments were run on AMD EPYC 7313 processors.
Our \href{https://anonymous.4open.science/r/FastDecomp-A573/README.md}{\textcolor{blue}{C++ implementation}} was compiled with GCC 11.5.0 in Release mode and timed runs were executed sequentially on one CPU core.
Each configuration is timed three times per input with a $20$-second computation budget per repetition, including preprocessing, and a $6$\,GiB memory limit per worker.
Preprocessing is computed once per input and distillation setting, and its time is charged to every applicable run.
Times exclude input generation, minimal-presentation computation, input/output, and table loading.

An input is completed only if all three repetitions finish; its time is their median.
We report completion percentages and mean and maximum times over completed inputs.
For matched comparisons, each pair uses only inputs completed by both methods: mean speedup is the ratio of mean times, and maximum speedup is the largest per-input time ratio.

\subsection{Results}
\label{subsec:experimental-results}

Preprocessing makes GD-ADJKF practical on these inputs: without it, no input completes under these limits; with it, all $800$ inputs complete, both with and without distillation (Figure~\ref{tab:synthetic-gd-adjkf}).
Preprocessing also increases AIDA's completion rate in every setting (Figure~\ref{tab:synthetic-djk}), but substantial differences remain.
At $(v,g,\rho)=(200,8,0.6)$ and $(200,8,0.5)$, AIDA with preprocessing and distillation completes $71\%$ and $5\%$ of inputs, respectively, compared with $100\%$ in both settings for GD-ADJKF.

Since completion sets differ, their means and maxima are not directly comparable.
Figure~\ref{tab:synthetic-matched} reports matched speedups with distillation enabled.
Here $n$ counts inputs completed by both methods, so a small $n$ in a comparison involving PG reflects failures of the AIDA baseline, even though PG completes all inputs.
Relative to plain AIDA, preprocessing followed by GD-ADJKF gives mean speedups between $3.80\times$ and $24.12\times$ across settings with shared completions, with individual speedups reaching $421.46\times$.

GD-ADJKF also improves on AIDA after the same preprocessing.
At $(200,8,0.7)$ and $(200,16,0.7)$, both methods complete all inputs, with mean speedups of $2.13\times$ and $2.74\times$, respectively.
The largest per-input speedups are $54.08\times$ and $79.90\times$, showing the benefit on particularly expensive AIDA inputs.
At $(200,8,0.6)$, the mean speedup is $5.65\times$ over $71$ shared completions, alongside $29$ additional completions.
At $(200,8,0.5)$, it is $4.09\times$ over the five shared completions, alongside $95$ additional completions.

\begin{figure}[htbp]
  \centering
  \caption{AIDA on 100 inputs per setting.
    Times are in milliseconds; means and maxima use completed inputs only.}
  \label{tab:synthetic-djk}
  \setlength{\tabcolsep}{4pt}
  \renewcommand{\arraystretch}{1.1}
  \resizebox{\linewidth}{!}{%
    \begin{tabular}{rrr rrr rrr rrr}
      \toprule
      & & & \multicolumn{3}{c}{No preprocessing} &
      \multicolumn{3}{c}{Preprocessing w/o distillation} &
      \multicolumn{3}{c}{Preprocessing w/ distillation} \\
      \cmidrule(lr){4-6}\cmidrule(lr){7-9}\cmidrule(lr){10-12}
      $v$ & $g$ & $\rho$ &
      Done (\%) & Mean (ms) & Max (ms) &
      Done (\%) & Mean (ms) & Max (ms) &
      Done (\%) & Mean (ms) & Max (ms) \\
      \midrule
      100 & 4 & 0.7 & 53.0 & 637.7 & 4742.6 & 100.0 & 36.5 & 62.0 & 100.0 & 30.2 & 57.2 \\
      100 & 8 & 0.7 & 73.0 & 379.6 & 8303.4 & 99.0 & 30.2 & 280.4 & 99.0 & 24.1 & 273.8 \\
      100 & 16 & 0.7 & 92.0 & 69.1 & 985.9 & 98.0 & 26.7 & 213.3 & 98.0 & 20.5 & 206.9 \\
      \addlinespace
      200 & 4 & 0.7 & 54.0 & 1849.5 & 14777.9 & 100.0 & 129.2 & 312.3 & 100.0 & 114.5 & 295.4 \\
      200 & 8 & 0.7 & 48.0 & 1129.1 & 9275.3 & 100.0 & 150.3 & 7408.6 & 100.0 & 137.3 & 7373.5 \\
      200 & 16 & 0.7 & 74.0 & 570.9 & 17780.7 & 100.0 & 149.6 & 8201.9 & 100.0 & 133.0 & 8226.9 \\
      \addlinespace
      200 & 8 & 0.6 & 3.0 & 1828.8 & 3991.4 & 71.0 & 1044.2 & 19032.0 & 71.0 & 1029.0 & 19175.9 \\
      200 & 8 & 0.5 & 0.0 & -- & -- & 5.0 & 2429.9 & 8729.3 & 5.0 & 2411.2 & 8731.3 \\
      \bottomrule
    \end{tabular}%
  }
\end{figure}

\begin{figure}[htbp]
  \centering
  \caption{
    GD-ADJKF with O1 and O2, using the same reporting conventions as Figure~\ref{tab:synthetic-djk}.
  }
  \label{tab:synthetic-gd-adjkf}
  \setlength{\tabcolsep}{4pt}
  \renewcommand{\arraystretch}{1.1}
  \resizebox{\linewidth}{!}{%
    \begin{tabular}{rrr rrr rrr rrr}
      \toprule
      & & & \multicolumn{3}{c}{No preprocessing} &
      \multicolumn{3}{c}{Preprocessing w/o distillation} &
      \multicolumn{3}{c}{Preprocessing w/ distillation} \\
      \cmidrule(lr){4-6}\cmidrule(lr){7-9}\cmidrule(lr){10-12}
      $v$ & $g$ & $\rho$ &
      Done (\%) & Mean (ms) & Max (ms) &
      Done (\%) & Mean (ms) & Max (ms) &
      Done (\%) & Mean (ms) & Max (ms) \\
      \midrule
      100 & 4 & 0.7 & 0.0 & -- & -- & 100.0 & 38.2 & 63.9 & 100.0 & 30.1 & 56.6 \\
      100 & 8 & 0.7 & 0.0 & -- & -- & 100.0 & 29.3 & 53.9 & 100.0 & 21.4 & 45.9 \\
      100 & 16 & 0.7 & 0.0 & -- & -- & 100.0 & 27.1 & 59.6 & 100.0 & 19.0 & 51.8 \\
      \addlinespace
      200 & 4 & 0.7 & 0.0 & -- & -- & 100.0 & 133.0 & 316.3 & 100.0 & 114.4 & 295.4 \\
      200 & 8 & 0.7 & 0.0 & -- & -- & 100.0 & 81.0 & 182.3 & 100.0 & 64.5 & 164.7 \\
      200 & 16 & 0.7 & 0.0 & -- & -- & 100.0 & 69.2 & 537.4 & 100.0 & 48.5 & 103.0 \\
      \addlinespace
      200 & 8 & 0.6 & 0.0 & -- & -- & 100.0 & 251.6 & 633.0 & 100.0 & 228.5 & 626.5 \\
      200 & 8 & 0.5 & 0.0 & -- & -- & 100.0 & 1888.9 & 12944.6 & 100.0 & 1859.4 & 12727.2 \\
      \bottomrule
    \end{tabular}%
  }
\end{figure}

\begin{figure}[htbp]
  \centering
  \caption{
    Matched speedups.
    A is plain AIDA; PA and PG use preprocessing with distillation followed by AIDA and GD-ADJKF, respectively.
    Each pair uses its own $n$ shared completions.
    Mean is the ratio of mean times; Max is the largest per-input ratio.
    Values above $1$ favor the right method; -- denotes no shared completions or an undefined ratio.
  }
  \label{tab:synthetic-matched}
  \setlength{\tabcolsep}{4pt}
  \renewcommand{\arraystretch}{1.1}
  \begin{tabular}{rrr rrr rrr rrr}
    \toprule
    & & & \multicolumn{3}{c}{A $\to$ PA} &
    \multicolumn{3}{c}{A $\to$ PG} &
    \multicolumn{3}{c}{PA $\to$ PG} \\
    \cmidrule(lr){4-6}\cmidrule(lr){7-9}\cmidrule(lr){10-12}
    $v$ & $g$ & $\rho$ & $n$ & Mean & Max & $n$ & Mean & Max & $n$ & Mean & Max \\
    \midrule
    100 & 4 & 0.7 & 53 & $24.15\times$ & $182.74\times$ & 53 & $24.12\times$ & $185.11\times$ & 100 & $1.00\times$ & $1.02\times$ \\
    100 & 8 & 0.7 & 73 & $19.63\times$ & $420.49\times$ & 73 & $19.70\times$ & $421.46\times$ & 99 & $1.13\times$ & $6.20\times$ \\
    100 & 16 & 0.7 & 92 & $3.78\times$ & $52.30\times$ & 92 & $3.80\times$ & $53.13\times$ & 98 & $1.11\times$ & $7.32\times$ \\
    \addlinespace
    200 & 4 & 0.7 & 54 & $16.64\times$ & $148.03\times$ & 54 & $16.64\times$ & $147.98\times$ & 100 & $1.00\times$ & $1.02\times$ \\
    200 & 8 & 0.7 & 48 & $21.31\times$ & $149.17\times$ & 48 & $21.32\times$ & $149.57\times$ & 100 & $2.13\times$ & $54.08\times$ \\
    200 & 16 & 0.7 & 74 & $12.55\times$ & $377.39\times$ & 74 & $12.85\times$ & $374.43\times$ & 100 & $2.74\times$ & $79.90\times$ \\
    \addlinespace
    200 & 8 & 0.6 & 3 & $18.60\times$ & $28.20\times$ & 3 & $18.60\times$ & $28.17\times$ & 71 & $5.65\times$ & $84.95\times$ \\
    200 & 8 & 0.5 & 0 & -- & -- & 0 & -- & -- & 5 & $4.09\times$ & $19.77\times$ \\
    \bottomrule
  \end{tabular}
\end{figure}

\noindent
{\bf Concluding remarks}: We showed that our preprocessing, distillation, and row grade distinctification improve the task of decomposition of persistence modules significantly compared to the state of the art.
A natural question to be investigated is whether and how these techniques can be applied directly to the input filtration inducing the persistence module rather than to its presentation.

\bibliography{lib}

\begin{thebibliography}{10}

\bibitem{Atiyah1956}
Michael~F. Atiyah.
\newblock On the {Krull-Schmidt} theorem with application to sheaves.
\newblock {\em Bulletin de la Soci\'et\'e Math\'ematique de France}, 84:307--317, 1956.
\newblock URL: \url{https://www.numdam.org/articles/10.24033/bsmf.1475/}, \href {https://doi.org/10.24033/bsmf.1475} {\path{doi:10.24033/bsmf.1475}}.

\bibitem{BKR14}
Ulrich Bauer, Michael Kerber, and Jan Reininghaus.
\newblock Clear and compress: Computing persistent homology in chunks.
\newblock In {\em Topological Methods in Data Analysis and Visualization III, Theory, Algorithms, and Applications}, pages 103--117. Springer, 2014.
\newblock \href {https://doi.org/10.1007/978-3-319-04099-8\_7} {\path{doi:10.1007/978-3-319-04099-8\_7}}.

\bibitem{BKRW14}
Ulrich Bauer, Michael Kerber, Jan Reininghaus, and Hubert Wagner.
\newblock {PHAT} - persistent homology algorithms toolbox.
\newblock In {\em Mathematical Software - {ICMS} 2014 - 4th International Congress, Seoul, South Korea, August 5-9, 2014. Proceedings}, volume 8592 of {\em Lecture Notes in Computer Science}, pages 137--143. Springer, 2014.
\newblock \href {https://doi.org/10.1007/978-3-662-44199-2\_24} {\path{doi:10.1007/978-3-662-44199-2\_24}}.

\bibitem{BS25}
Ulrich Bauer and Luis Scoccola.
\newblock Multi-parameter persistence modules are generically indecomposable.
\newblock {\em International Mathematics Research Notices}, 2025(5), 2025.
\newblock URL: \url{http://dx.doi.org/10.1093/imrn/rnaf034}, \href {https://doi.org/10.1093/imrn/rnaf034} {\path{doi:10.1093/imrn/rnaf034}}.

\bibitem{Bjerkevik26}
Bakke~H\aa{}vard Bjerkevik.
\newblock Stabilizing decomposition of multiparameter persistence modules.
\newblock {\em Foundations of Computational Mathematics}, 26(08):939--998, 2026.

\bibitem{ChistovIvanyosKarpinski1997}
Alexander Chistov, G{\'a}bor Ivanyos, and Marek Karpinski.
\newblock Polynomial time algorithms for modules over finite dimensional algebras.
\newblock In {\em Proceedings of the 1997 International Symposium on Symbolic and Algebraic Computation}, ISSAC '97, pages 68--74. ACM, 1997.
\newblock \href {https://doi.org/10.1145/258726.258751} {\path{doi:10.1145/258726.258751}}.

\bibitem{deSMV11}
Vin de~Silva, Dmitriy Morozov, and Mikael Vejdemo-Johansson.
\newblock Dualities in persistent (co)homology.
\newblock {\em Inverse Problems}, 27(12):124003, 2011.
\newblock \href {https://doi.org/10.1088/0266-5611/27/12/124003} {\path{doi:10.1088/0266-5611/27/12/124003}}.

\bibitem{dey2014computing}
Tamal~K Dey, Fengtao Fan, and Yusu Wang.
\newblock Computing topological persistence for simplicial maps.
\newblock In {\em Proceedings of the thirtieth annual symposium on Computational geometry}, pages 345--354, 2014.

\bibitem{DJK25}
Tamal~K. Dey, Jan Jendrysiak, and Michael Kerber.
\newblock Decomposing multiparameter persistence modules.
\newblock In {\em 41st International Symposium on Computational Geometry, SoCG 2025}, volume 332 of {\em LIPIcs}, pages 41:1--41:19. Schloss Dagstuhl - Leibniz-Zentrum f{\"{u}}r Informatik, 2025.
\newblock URL: \url{https://doi.org/10.4230/LIPIcs.SoCG.2025.41}, \href {https://doi.org/10.4230/LIPICS.SOCG.2025.41} {\path{doi:10.4230/LIPICS.SOCG.2025.41}}.

\bibitem{DX22}
Tamal~K. Dey and Cheng Xin.
\newblock Generalized persistence algorithm for decomposing multiparameter persistence modules.
\newblock {\em J. Appl. Comput. Topol.}, 6(3):271--322, 2022.
\newblock URL: \url{https://doi.org/10.1007/s41468-022-00087-5}, \href {https://doi.org/10.1007/S41468-022-00087-5} {\path{doi:10.1007/S41468-022-00087-5}}.

\bibitem{EH10}
Herbert Edelsbrunner and John Harer.
\newblock {\em Computational Topology: An Introduction}.
\newblock Applied Mathematics. American Mathematical Society, 2010.

\bibitem{Holt98}
Derek~F. Holt.
\newblock The meataxe as a tool in computational group theory.
\newblock In {\em The Atlas of Finite Groups - Ten Years On}, page 74–81. Cambridge University Press, 1998.
\newblock \href {https://doi.org/10.1017/CBO9780511565830.011} {\path{doi:10.1017/CBO9780511565830.011}}.

\bibitem{jendrysiak2026computinghomomorphismsposetrepresentations}
Jan Jendrysiak.
\newblock Computing homomorphisms of poset representations with applications to {Multiparameter Persistence}, 2026.
\newblock URL: \url{https://arxiv.org/abs/2604.10381}, \href {https://arxiv.org/abs/2604.10381} {\path{arXiv:2604.10381}}.

\bibitem{benchmarks_aida}
Jan Jendrysiak and Michael Kerber.
\newblock Aida benchmarks {SoCG} 2025 [data set].
\newblock Graz University of Technology, 2025.
\newblock \href {https://doi.org/10.3217/ag750-fq560} {\path{doi:10.3217/ag750-fq560}}.

\bibitem{lesnickwright}
Michael Lesnick and Matthew Wright.
\newblock Computing minimal presentations and bigraded betti numbers of 2-parameter persistent homology.
\newblock {\em SIAM Journal on Applied Algebra and Geometry}, 6(2):267--298, 2022.
\newblock \href {https://arxiv.org/abs/https://doi.org/10.1137/20M1388425} {\path{arXiv:https://doi.org/10.1137/20M1388425}}, \href {https://doi.org/10.1137/20M1388425} {\path{doi:10.1137/20M1388425}}.

\bibitem{Linckelmann2014}
Markus Linckelmann.
\newblock Representation theory of finite-dimensional algebras, 2014.
\newblock Lecture notes, November 18, 2014.
\newblock URL: \url{https://ltcc.ac.uk/media/qmul-images/Representation-Theory-Notes-.pdf}.

\bibitem{Parker84}
Richard~A. Parker.
\newblock The computer calculation of modular characters (the meat-axe).
\newblock In {\em Computational Group Theory}, pages 267--274. Academic Press, 1984.

\bibitem{gudhi:urm}
The~GUDHI Project.
\newblock {\em GUDHI User and Reference Manual}.
\newblock GUDHI Editorial Board, 3.13.0 edition, 2026.
\newblock URL: \url{https://gudhi.inria.fr/doc/3.13.0/}.

\bibitem{RingelSchroer2015}
Claus~Michael Ringel and Jan Schr{\"o}er.
\newblock Representation theory of algebras i: Basic concepts, 2015.
\newblock Lecture notes, October 19, 2015.
\newblock URL: \url{https://www.math.uni-bielefeld.de/~ringel/opus/rs1.pdf}.

\bibitem{Wedderburn1937}
J.~H.~M. Wedderburn.
\newblock Note on algebras.
\newblock {\em Annals of Mathematics}, 38(4):854--856, 1937.
\newblock \href {https://doi.org/10.2307/1968842} {\path{doi:10.2307/1968842}}.

\end{thebibliography}
\bibliographystyle{plainurl}

\subparagraph{AI Statement}

The paper has been mostly written by the authors.
The ideas are theirs.
ChatGPT~6 (Chat mode and Codex) was used to assist with prose (grammar checks, reformulations), mathematics (proof checking, suggestions for arguments, especially for the row grade distinctification), and implementation. 

\appendix

\section{Minimality of generators and relations}
\label{app:row-minimality}

Let $P^1\stackrel{p}{\longrightarrow}P^0\twoheadrightarrow M$ be a presentation represented by $\mathbf P$, and let $f_1, \ldots, f_m$ be the homogeneous basis generators of $P^0$ corresponding to its rows.

We first show that $\mathbf P$ is row-minimal if and only if the images of the $f_i$ minimally generate $M$.
If $\mathbf P$ is not row-minimal, some $P_{ij} \ne 0$ has $\gr(r_i) = \gr(c_j)$.
The corresponding relation has a nonzero scalar coefficient on $f_i$, so it expresses the image of $f_i$ in terms of the other generators.
Thus the generating set is not minimal.

Conversely, suppose $\mathbf P$ is row-minimal.
Every homogeneous element of $\im p$ of grade $\mathbf g$ involves only generators of grades strictly smaller than $\mathbf g$.
If the image of some $f_i$ were generated by the others, taking the homogeneous component of grade $\gr(r_i)$ would give an element of $\im p$ with coefficient $1$ on $f_i$, a contradiction.

We next show that $\mathbf P$ is semi column-minimal if and only if the images of the relation generators minimally generate $\im p$.
If one image is generated by the others, taking the homogeneous component of its grade expresses its column as a linear combination of columns of smaller or equal grade.
Admissible column additions therefore clear that column.

Conversely, suppose $\mathbf P \mathbf V$ has a zero column for an invertible graded matrix $\mathbf V$.
The corresponding column of $\mathbf V$ gives a dependence among the original columns of $\mathbf P$.
Since $\mathbf V$ is invertible and graded, its equal-grade diagonal blocks are invertible, so this dependence has a nonzero scalar coefficient on at least one relation generator.
That generator's image is therefore generated by the others, and the generating set is not minimal.

\section{Implementation of GD-ADJKF}
\label{app:implementation-of-gd-adjkf}

Our implementation over $\mathbb F_2$ uses two optimizations in GD: O1 computes $\mathcal T$ without first constructing $\mathcal E$, and O2 accelerates primitive-idempotent computation.
The subsequent generator basis change, grade refinement, and ADJKF call are unchanged.

\subsection{O1: Computing the equal-grade algebra directly}

Algorithm~\ref{alg:generator-distinctification} describes solving for a basis of compatible pairs $(\mathbf U, \mathbf V)$, retaining the $\mathbf U$ components and getting a basis of $\mathcal E$, and finally using $\pi$ to get a basis for $\mathcal T$.
We end up computing a lot of things that we do not need for the later part of the algorithm.
O1 computes $\mathcal T$ by eliminating the relation-map variables $\mathbf V$ and then the strictly grade-lowering entries of $\mathbf U$, retaining only its equal-grade action.

We write $\mathbf A[i, :]$ and $\mathbf A[:, j]$ for the $i$th row and $j$th column of $\mathbf A$, respectively, and $\mathbf A_{\leq \mathbf g}$ for the submatrix formed by columns with grade at most $\mathbf g$.

The equation $\mathbf U \mathbf P = \mathbf P \mathbf V$ can be written column by column as $\mathbf U \mathbf P[:, j] = \mathbf P \mathbf V[:, j]$ for each $j$.
Therefore, for an admissible $\mathbf U$, an admissible $\mathbf V$ satisfying this equation exists if and only if $\mathbf U \mathbf P[:, j]$ is in the column span of $\mathbf P_{\leq \mathbf h_j}$ for every $j$.
Notice that the latter interpretation has no mention of $\mathbf V$.
To impose it, first reduce $\mathbf P_{\leq \mathbf h_j}$ to obtain a column-space basis, then reduce the column $\mathbf U \mathbf P[:, j]$ against this basis.
Here and below, reduction against a basis clears the entry at every pivot row of that basis, not just the leading nonzero entry of the column being reduced.
The remaining entries are linear expressions in the admissible entries of $\mathbf U$.
Setting these expressions to zero gives precisely the equations requiring $\mathbf U \mathbf P[:, j]$ to lie in that column span.
The same reduced basis is reused for all columns with the same grade.
This shows we can get to a basis for $\mathcal E$ without solving for the $\mathbf V$s.
The same principle of imposing compatibility directly on generator images, without introducing relation-map variables, is used in~\cite[Section~4]{jendrysiak2026computinghomomorphismsposetrepresentations}.

Now, we show how we can compute which equal-grade entries of $\mathbf U$ can be extended to a compatible $\mathbf U$.
First, some of the strictly grade-lowering variables can be removed using the relations without affecting the equal-grade entries.
This simplifies the next step.
The image of the generator corresponding to row $i$ of $\mathbf P$, of grade $\mathbf g_i$, is column $i$ of $\mathbf U$.
We can reduce this column against a column-space basis of $\mathbf P_{\leq \mathbf g_i}$\footnote{A previously computed reduced basis can be reused whenever the available relation columns have the same span, in particular when the same columns lie below both grades.}, since changing a generator image by a relation preserves compatibility.
By row-minimality, these relation columns involve only generators of grades strictly smaller than $\mathbf g_i$, so this reduction does not change any equal-grade entry of $\mathbf U$.
Thus every compatible $\mathbf U$ has a reduced representative with the same equal-grade entries and, in each column corresponding to a generator of grade $\mathbf g_i$, zeros at the pivot rows of the reduced column-space basis of $\mathbf P_{\leq \mathbf g_i}$.
We can therefore fix those entries to zero and keep the remaining entries as variables.

The remaining strictly grade-lowering variables cannot simply be set to zero, since they may be needed for compatibility.
Let $\mathbf a$ contain the equal-grade variables and $\mathbf b$ contain the remaining strictly grade-lowering variables.
In each compatibility equation obtained above, group the terms involving equal-grade variables separately from those involving strictly grade-lowering variables.
Collecting their coefficients gives matrices $\mathbf A$ and $\mathbf B$, respectively, so the same equations become $\mathbf A \mathbf a + \mathbf B \mathbf b = 0$.
We want the choices of $\mathbf a$ for which some $\mathbf b$ satisfies these equations, without computing $\mathbf b$ itself.
Such a $\mathbf b$ exists exactly when $\mathbf A \mathbf a$ lies in the column span of $\mathbf B$.
This uses the same column-span test as the elimination of the $\mathbf V$ variables above.
Fully reduce each column of $\mathbf A$ against a reduced column-space basis of $\mathbf B$, and let $\mathbf A^\prime$ contain the resulting columns.
Then $\mathbf A^\prime \mathbf a = 0$ holds exactly when $\mathbf a$ admits a compatible extension.
Writing a basis of this kernel as equal-grade block diagonal matrices gives a basis of $\mathcal T$.

\subsection{O2: Certifying primitive idempotents}

The primitive-idempotent routine seeks a complete family of primitive orthogonal idempotents whose sum is the identity.
O2 helps certify when no further splitting is possible, avoiding a call to the general primitive-idempotent routine.

First, we describe the splitting step, which is used with or without O2.
Let $\mathcal A \subseteq \Mat_{r \times r}(\mathbb F_2)$ be the current algebra, initially $\mathcal T$, with basis $\mathbf A_1, \ldots, \mathbf A_b$ and identity $\mathbf I_r$.
For each basis matrix, we test both $\mathbf A_i$ and $\mathbf I_r + \mathbf A_i$.
For a tested matrix $\mathbf X$, repeated squaring gives $\mathbf X^q$, where $q$ is a power of two satisfying $q \geq r$.
By Fitting's lemma~\cite[Lemma~6.1]{RingelSchroer2015}, $\mathbb F_2^r = \im \mathbf X^q \oplus \Ker \mathbf X^q$.
If $\mathbf X^q = 0$, then $\mathbf X$ is nilpotent; if it has full rank, then $\mathbf X$ is invertible.
Otherwise, both subspaces are nonzero, and we construct a nontrivial idempotent that acts as the identity on $\im \mathbf X^q$ and as zero on $\Ker \mathbf X^q$, as follows.

Choose bases of $\im \mathbf X^q$ and $\Ker \mathbf X^q$ and concatenate them into an invertible matrix $\mathbf S$.
If $k = \dim \im \mathbf X^q$, then $\mathbf e = \mathbf S \diag(\mathbf I_k, \mathbf 0) \mathbf S^{-1}$ acts as the identity on the image and as zero on the kernel.
Thus $\mathbf e^2 = \mathbf e$, and neither $\mathbf e$ nor $\mathbf I_r - \mathbf e$ is zero.
Moreover, this projection is a polynomial in $\mathbf X$, so it belongs to $\mathcal A$.
The matrix $\mathbf X^q$ itself need not be idempotent.
We next seek to split each of these two parts further.
To split the part selected by $\mathbf e$, we need an idempotent $\mathbf f \in \mathcal A$, different from $0$ and $\mathbf e$, that acts within $\im \mathbf e$ and is zero on $\Ker \mathbf e$.
Equivalently, $\mathbf e \mathbf f = \mathbf f \mathbf e = \mathbf f$, so $\mathbf f$ belongs to $\mathbf e \mathcal A \mathbf e$.
Such an idempotent gives the further splitting $\mathbf e = \mathbf f + (\mathbf e - \mathbf f)$ into nonzero orthogonal idempotents.
We continue splitting by applying the same procedure to $\mathbf e \mathcal A \mathbf e$ and $(\mathbf I_r - \mathbf e) \mathcal A (\mathbf I_r - \mathbf e)$, represented on the two smaller image spaces.
In particular, we compute $\mathbf e \mathcal A \mathbf e$ by forming $\mathbf e \mathbf A_i \mathbf e$ for every basis matrix $\mathbf A_i$ and extracting a basis of their span.
Using the same change of basis $\mathbf S$, each resulting matrix has the form
\begin{displaymath}
  \mathbf S^{-1}(\mathbf e \mathbf A_i \mathbf e) \mathbf S
  =
  \begin{pmatrix}
    \mathbf B_i & 0\\
    0 & 0
  \end{pmatrix},
  \qquad
  \mathbf B_i \in \Mat_{k\times k} (\mathbb F_2).
\end{displaymath}
We recurse using the $k \times k$ matrices $\mathbf B_i$, with identity $\mathbf I_k$.
We do the same for $(\mathbf I_r - \mathbf e) \mathcal A (\mathbf I_r - \mathbf e)$ on $\Ker \mathbf e$.
The resulting idempotents are then expressed in the original coordinates.

If none of the tested matrices gives a split, every $\mathbf A_i$ and $\mathbf I_r + \mathbf A_i$ is either invertible or nilpotent.
However, this does not prove that $\mathbf I_r$ is primitive: a linear combination of basis matrices might still give a split.
O2 searches for a nonzero vector $\mathbf v$ such that each basis matrix $\mathbf A_i$ either sends $\mathbf v$ to zero, $\mathbf A_i \mathbf v = 0$, or leaves it unchanged, $\mathbf A_i \mathbf v = \mathbf v$.
Equivalently, $\mathbf v$ must be a common eigenvector of the basis matrices with eigenvalues in $\mathbb F_2$.
Finding such a vector proves that the identity of the current algebra is primitive, but the converse need not hold.
Initially, the identity being certified is $\mathbf I_m$ in $\mathcal T$; in a recursive call on $\mathbf e \mathcal A \mathbf e$, it is $\mathbf e$, represented by the identity matrix on $\im \mathbf e$.
The following lemma justifies this certificate.

\begin{lemma}
  Suppose every $\mathbf A_i$ and $\mathbf I_r + \mathbf A_i$ is either invertible or nilpotent, and the basis matrices have a common nonzero eigenvector over $\mathbb F_2$.
  Then $\mathbf I_r$ is primitive in $\mathcal A$.
\end{lemma}

\begin{proof}
  Let $\mathbf v$ be a common nonzero eigenvector.
  Every matrix $\mathbf A \in \mathcal A$ then satisfies $\mathbf A \mathbf v = \lambda(\mathbf A) \mathbf v$ for some $\lambda(\mathbf A) \in \mathbb F_2$.
  Since addition and multiplication of matrices induce addition and multiplication of these scalars, $\lambda: \mathcal A \to \mathbb F_2$ is an algebra homomorphism.
  Let $\mathcal K = \Ker \lambda = \{\mathbf A \in \mathcal A \mid \lambda(\mathbf A) = 0\}$, the ideal of matrices sending the common eigenvector to zero.
  For each $i$, $(\mathbf A_i - \lambda(\mathbf A_i) \mathbf I_r) \mathbf v = \mathbf A_i \mathbf v - \lambda(\mathbf A_i) \mathbf v = 0$, so $\mathbf A_i - \lambda(\mathbf A_i) \mathbf I_r$ is singular and must therefore be nilpotent by assumption.
  Take any $\mathbf A \in \mathcal K$, which can be written as $\mathbf A = \sum_i a_i \mathbf A_i$ since the $\mathbf A_i$s form a basis of $\mathcal A$.
  Since $\mathbf A \in \mathcal K$ and $\lambda$ is a homomorphism, $\lambda(\mathbf A) = \sum_i a_i \lambda(\mathbf A_i) = 0$.
  Then, $\mathbf A = \sum_i a_i \mathbf A_i = \sum_i a_i \mathbf A_i - \sum_i a_i \lambda(\mathbf A_i) \mathbf I_r = \sum_i a_i (\mathbf A_i - \lambda(\mathbf A_i) \mathbf I_r)$.
  Thus, $\mathcal K$ is spanned by the $(\mathbf A_i - \lambda(\mathbf A_i) \mathbf I_r)$s.

  Since $\mathcal K$ is finite-dimensional, closed under multiplication, and spanned by nilpotent matrices, Wedderburn's nilpotence theorem~\cite[Theorem~1]{Wedderburn1937} implies that $\mathcal K$ is nilpotent.
  In particular, every element of $\mathcal K$ is nilpotent.
  To see that $\mathbf I_r$ is primitive, let $\mathbf e \in \mathcal A$ be an idempotent.
  If $\lambda(\mathbf e) = 0$, then $\mathbf e \in \mathcal K$, so $\mathbf e$ is nilpotent.
  Since $\mathbf e^n = \mathbf e$ for every $n \geq 1$, this forces $\mathbf e = 0$.
  If $\lambda(\mathbf e) = 1$, then $\mathbf I_r - \mathbf e \in \mathcal K$ is idempotent, so the same argument gives $\mathbf I_r - \mathbf e = 0$.
  Thus the only idempotents in $\mathcal A$ are $0$ and $\mathbf I_r$, and $\mathbf I_r$ is primitive.
\end{proof}

To find such a vector, start with the whole vector space as a candidate subspace.
For each basis matrix $\mathbf A_i$, replace every current candidate subspace $W$ by the nonzero intersections $W \cap \Ker \mathbf A_i$ and $W \cap \Ker(\mathbf A_i - \mathbf I_r)$.
After all basis matrices have been processed, any nonzero vector in a surviving subspace is a common eigenvector.
If no subspace survives, this search gives no certificate.

To reduce the cost of this search, the implementation first groups coordinate indices into connected components, joining $u$ and $v$ whenever some basis matrix has a nonzero entry in position $(u,v)$.
Each component spans a subspace preserved by every matrix in $\mathcal A$.
The search is performed on a smallest component, and a vector found there is extended by zero to the remaining coordinates.

When this certificate succeeds, the routine returns $\mathbf I_r$ as a primitive idempotent.
Otherwise, it calls the general primitive-idempotent routine.
Note that failure of the certificate does not imply that the identity is decomposable.

\section{Matrix calculations for the running example}
\label{app:example-calculations}

We compute the admissible pairs $(\mathbf U,\mathbf V)$ satisfying $\mathbf U\mathbf C=\mathbf C\mathbf V$ for the matrix $\mathbf C$ in Figure~\ref{fig:running-example-remaining}.
The row and column grades determine which entries of $\mathbf U$ and $\mathbf V$ may be nonzero.
Writing variables at these positions gives
\begingroup
\renewcommand{\kbldelim}{(}
\renewcommand{\kbrdelim}{)}
\begin{align*}
\mathbf U\mathbf C
&=
\kbordermatrix{
        & (0,1)   & (0,1)   & (1,1) \\
  (0,1) & U_{1,1} & U_{1,2} & U_{1,3} \\
  (0,1) & U_{2,1} & U_{2,2} & U_{2,3} \\
  (1,1) & 0       & 0       & U_{3,3}
}
\kbordermatrix{
        & (1,3) & (2,2) & (2,2) & (3,1) \\
  (0,1) & 0     & 1     & 0     & 1     \\
  (0,1) & 0     & 0     & 1     & 1     \\
  (1,1) & 1     & 1     & 0     & 1
}
\\[1ex]
&=
\kbordermatrix{
        & (1,3)   & (2,2)             & (2,2)   & (3,1) \\
  (0,1) & U_{1,3} & U_{1,1}+U_{1,3} & U_{1,2} & U_{1,1}+U_{1,2}+U_{1,3} \\
  (0,1) & U_{2,3} & U_{2,1}+U_{2,3} & U_{2,2} & U_{2,1}+U_{2,2}+U_{2,3} \\
  (1,1) & U_{3,3} & U_{3,3}         & 0       & U_{3,3}
}
\\[2ex]
\mathbf C\mathbf V
&=
\kbordermatrix{
        & (1,3) & (2,2) & (2,2) & (3,1) \\
  (0,1) & 0     & 1     & 0     & 1     \\
  (0,1) & 0     & 0     & 1     & 1     \\
  (1,1) & 1     & 1     & 0     & 1
}
\kbordermatrix{
        & (1,3)   & (2,2)   & (2,2)   & (3,1) \\
  (1,3) & V_{1,1} & 0       & 0       & 0       \\
  (2,2) & 0       & V_{2,2} & V_{2,3} & 0       \\
  (2,2) & 0       & V_{3,2} & V_{3,3} & 0       \\
  (3,1) & 0       & 0       & 0       & V_{4,4}
}
\\[1ex]
&=
\kbordermatrix{
        & (1,3)   & (2,2)   & (2,2)   & (3,1) \\
  (0,1) & 0       & V_{2,2} & V_{2,3} & V_{4,4} \\
  (0,1) & 0       & V_{3,2} & V_{3,3} & V_{4,4} \\
  (1,1) & V_{1,1} & V_{2,2} & V_{2,3} & V_{4,4}
}
\end{align*}
\endgroup

Equating corresponding entries and simplifying gives
\begin{align*}
  U_{1,3} = U_{2,3} = U_{1,2} = V_{2,3} &= 0, \\
  U_{1,1} = U_{3,3} = V_{1,1} = V_{2,2} &= V_{4,4}, \\
  U_{2,1} &= V_{3,2}, \\
  U_{2,2} &= V_{3,3}, \\
  U_{2,1} + U_{1,1} &= U_{2,2}.
\end{align*}
For example, the first column forces $U_{1,3} = U_{2,3} = 0$ and $U_{3,3} = V_{1,1}$.
The third column forces $V_{2,3} = U_{1,2} = 0$ and $U_{2,2} = V_{3,3}$.
The second and fourth columns give the remaining equalities.

Set $a = U_{1,1}$ and $b = U_{2,1}$.
Then $U_{2,2} = V_{3,3} = a + b$, $V_{3,2} = b$, and $U_{3,3} = V_{1,1} = V_{2,2} = V_{4,4} = a$.
All remaining admissible entries are zero.
Conversely, every choice of $a, b \in \mathbb F_2$ satisfies these equations.
This gives exactly the pairs displayed in Section~\ref{subsec:generator-top}.
Their $\mathbf U$ components are supported within equal-grade blocks, so applying $\pi$ leaves them unchanged and gives the stated algebra $\mathcal T$.

\end{document}